\documentclass[12pt]{article}

\usepackage[a4paper,margin=1in]{geometry}
\usepackage{amsmath,amssymb,amsthm,mathtools}
\usepackage{enumitem}
\usepackage{graphicx,xcolor}
\usepackage{microtype}
\usepackage[colorlinks=true,linkcolor=blue,citecolor=blue,urlcolor=blue]{hyperref}
\usepackage{aliascnt}
\usepackage[nameinlink,noabbrev]{cleveref}

\allowdisplaybreaks

\theoremstyle{plain}
\newtheorem{theorem}{Theorem}[section]
\newaliascnt{proposition}{theorem}
\newtheorem{proposition}[proposition]{Proposition}
\aliascntresetthe{proposition}
\newaliascnt{lemma}{theorem}
\newtheorem{lemma}[lemma]{Lemma}
\aliascntresetthe{lemma}
\newaliascnt{corollary}{theorem}
\newtheorem{corollary}[corollary]{Corollary}
\aliascntresetthe{corollary}

\theoremstyle{plain}
\newtheorem{introtheorem}{Theorem}

\crefname{introtheorem}{theorem}{theorems}
\Crefname{introtheorem}{Theorem}{Theorems}

\theoremstyle{definition}
\newaliascnt{definition}{theorem}
\newtheorem{definition}[definition]{Definition}
\aliascntresetthe{definition}
\newaliascnt{example}{theorem}
\newtheorem{example}[example]{Example}
\aliascntresetthe{example}

\theoremstyle{remark}
\newaliascnt{remark}{theorem}
\newtheorem{remark}[remark]{Remark}
\aliascntresetthe{remark}

\newcommand{\B}{\mathbb B}

\newcommand{\R}{\mathbb R}
\newcommand{\Sph}{\mathbb S}

\newcommand{\cK}{\mathcal K}
\newcommand{\cQ}{\mathcal Q}
\newcommand{\inte}{\operatorname{int}}
\newcommand{\diam}{\operatorname{diam}}
\newcommand{\Id}{\operatorname{Id}}

\newcommand{\eps}{\varepsilon}
\newcommand{\e}{\mathrm e}

\renewcommand{\epsilon}{\varepsilon}

\numberwithin{equation}{section}

\DeclareMathOperator{\GL}{\mathrm{GL}}

\title{Polar--Minkowski Continued Fractions}
\author{Ilya
  Molchanov\footnote{Institute of Mathematical Statistics and
    Actuarial Science, University of Bern, Alpeneggstrasse 22,
    CH-3012 Bern, Switzerland; ilya.molchanov@unibe.ch}\; and Matthias
  Reitzner\footnote{Universit\"at Osnabr\"uck, Fachbereich 6:
    Mathematik/Informatik, Albrechtstr. 28a, 49076 Osnabr\"uck, Germany;
    matthias.reitzner@uni-osnabrueck.de }}

\date{\today}

\begin{document}

\maketitle

\begin{abstract}
  We study continued fractions of convex bodies defined by
  Minkowski addition and polarity. For a fixed compact convex
  set $L$ containing the origin, the iteration
  $K\mapsto(K+L)^\circ$ converges in the Hausdorff metric
  from every such initial set if and only if $0\in\inte L$.
  In this case the common limit $K_L$ is the unique convex body
  satisfying
  $K_L^\circ=K_L+L$, and the map $L\mapsto K_L$ is
  nonexpansive in the Thompson metric.
  We call the bodies in its range \emph{quadratic irrational
  bodies}. Every sufficiently small positive dilate of a
  $C^2_+$ body containing the origin in its interior is
  quadratic irrational. Consequently, quadratic irrational
  bodies are dense up to dilation. For $d\ge2$, the bodies admitting
  such a dilate form a dense meagre set.

  For variable coefficients, we characterise local Hausdorff
  convergence in terms of a series of support function values.
  When each coefficient contains the origin in its interior,
  we obtain a sharp rate of convergence in the Thompson
  distance. Under uniform shape bounds, convergence is 
  equivalent to divergence of the sum of the centred inradii
  of the coefficients. Without such bounds, divergence of
  this sum does not ensure convergence, even for
  origin-symmetric ellipses.
\end{abstract}



\section{Introduction}

Minkowski addition and polarity are geometric counterparts of addition
and reciprocation in a numerical continued fraction. Let $\cK_0^d$
denote the family of convex bodies in $\R^d$ containing the origin in
their interiors. For compact convex sets $L$ and $K$ containing the
origin, put
\[
  P_L(K):=(L+K)^\circ.
\]
Given $L_1,L_2,\ldots\in\cK_0^d$ and a compact convex terminal set
$T$ containing the origin, write
\[
  P_{1:n}(T):=P_{L_1}\circ\cdots\circ P_{L_n}(T).
\]
The \emph{standard approximants} are $K_n:=P_{1:n}(\{0\})$, $n\geq1$. 

Let $\B^d$ be the Euclidean unit ball. If $L_j=\ell_j\B^d$ with
$\ell_j>0$, then $K_n=[\ell_1,\ldots,\ell_n]\B^d$, where
\[
  [\ell_1]=\ell_1^{-1},\qquad
  [\ell_1,\ldots,\ell_n]
  =\big(\ell_1+[\ell_2,\ldots,\ell_n]\big)^{-1}, \quad n\ge2.
\]
By the Seidel--Stern and Stern--Stolz theorems, these approximants
converge if and only if $\sum_j\ell_j=\infty$, see
\cite[Theorems~1.1 and~1.2]{BeardonShort2010}. Euler showed that
if the $\ell_j$ are positive integers and the sequence is eventually
periodic, then the limit is a quadratic irrational.

Passing from balls to convex bodies raises two questions. Under what
geometric conditions do the approximants converge to a common limit
for every terminal set $T$? When does divergence of the sum of the
centred inradii characterise convergence? The role of shape is already
apparent in the plane, where enlarging the coefficients of a
convergent continued fraction can make it diverge.

Molchanov \cite{Molchanov2015} introduced these continued fractions in
partially ordered semigroups with an order-reversing involution and
specialised the construction to convex sets and convex functions.
That work established the basic order properties and gave convergence
criteria, including one for constant coefficients in terms of an
odd-indexed approximant \cite[Theorem~4.3]{Molchanov2015}.
Milman and Rotem \cite{MR3837277,MR3660690} studied related
irrational constructions in convex geometry.

We first consider a constant coefficient $L$, allowing the origin
to lie on its boundary.

\begin{introtheorem}\label{thm:intro-one}
  Let $L$ be a compact convex set containing the origin. The iteration
  \[
    K_{n+1}=P_L(K_n)=(K_n+L)^\circ,\qquad n\ge0,
  \]
  converges in the Hausdorff metric $d_H$ for every $K_0\in\cK_0^d$
  if and only if $0\in\inte L$.
\end{introtheorem}

When $0\in\inte L$, convergence is exponential and uniform over all
compact convex initial sets containing the origin. The common limit
$K_L$ is the unique solution in $\cK_0^d$ of
\begin{equation}\label{eq:KL-first}
  K_L^\circ=K_L+L.
\end{equation}
\Cref{thm:fixed-convergence} proves \Cref{thm:intro-one} and gives
the sharp exponential rate. The proof uses the Thompson
metric $d_T$, see \cite{LemmensNussbaum2012,Thompson1963}. In this metric
polarity is an isometry, and Minkowski addition by $L$ is a strict
contraction on a suitable order interval invariant under $P_L$.
A related argument gives a unique attracting fixed point of
$K\mapsto(G(K+L))^\circ$ for every invertible linear map $G$
(\Cref{thm:affine-fixed}). For the equation $K=(GK)^\circ$, existence
and uniqueness depend on $G$, see \cite{ReemReich2018}.

For $L=\ell\B^d$ with $\ell>0$, equation \eqref{eq:KL-first} reduces to
$x^{-1}=x+\ell$ for the radius $x$ of $K_L$. If $\ell$ is a positive
integer, $x$ is a quadratic irrational. This motivates calling the
bodies $K_L$ \emph{quadratic irrational bodies}. The solution map
$\Phi\colon L\mapsto K_L$ is nonexpansive in the Thompson metric
and is a homeomorphism onto its image $\cQ_0^d:=\Phi(\cK_0^d)$.
Its iterates converge to $2^{-1/2}\B^d$ for every $L\in\cK_0^d$.

Up to positive dilations about the origin, quadratic irrational
bodies are dense in $\cK_0^d$.

\begin{introtheorem}\label{thm:intro-two}
  Suppose $d\ge2$. For every $K\in\cK_0^d$ and $\eps>0$, there exist
  a body $C\in\cK_0^d$ of class $C^2_+$ and a number $\lambda>0$
  such that
  \[
    d_H(C,K)<\eps,\qquad \lambda C\in\cQ_0^d.
  \]
\end{introtheorem}

By \Cref{thm:smooth-abundance}, every sufficiently small positive
dilate of a $C^2_+$ body in $\cK_0^d$ is quadratic irrational.
\Cref{cor:smooth-dense} proves \Cref{thm:intro-two} with the additional
conclusion that $C$ can be chosen to preserve all orthogonal
symmetries of $K$ simultaneously. The bodies admitting a quadratic
irrational dilate form a dense meagre $F_\sigma$ set
(\Cref{prop:dilation-category}). Consequently, continuous functionals invariant under
positive dilations about the origin have the same infimum and supremum
on $\cQ_0^d$ as on $\cK_0^d$ (\Cref{thm:quadratic-transfer}).
In particular, the infimum of the Mahler volume product is unchanged
when we restrict attention to quadratic irrational bodies. This also
holds in the origin-symmetric case (\Cref{thm:volume-product-reduction}).

We now return to variable coefficients $L_j\in\cK_0^d$.
Since each $P_{L_j}$ reverses inclusion, the even approximants
increase and the odd approximants decrease, with limits
$K^-\subset K^+$, respectively. If $K^-=K^+$, then $P_{1:n}(T)$
converges to their common limit in both metrics, uniformly over
all terminal sets $T$.
By \Cref{thm:vector-series-criterion}, the limits are distinct if and
only if there is a sequence $(x_j)_{j\ge1}$ in $\R^d$ satisfying
\[
  x_j-x_{j+2}\in L_{j+1}\quad(j\ge1),\qquad
  \liminf_{j\to\infty}\langle x_j,x_{j+1}\rangle>1,\qquad
  \sum_{j=1}^\infty h_{L_j}(x_j)<\infty,
\]
where $h_L$ denotes the support function of $L$. This criterion also
applies to arbitrary compact convex coefficients containing the origin
when convergence is understood in the local Hausdorff topology.

A sufficient condition for convergence involves only adjacent pairs
of coefficients. Under a uniform bound on their shapes, we also
obtain an exact analogue of the scalar convergence criterion.

\begin{introtheorem}\label{thm:intro-three}
  Let $L_j\in\cK_0^d$ for $j\ge1$ and put
  \[
    c_j:=\max\{c>0:cL_{j+1}^\circ\subset L_j\},\qquad
    S_{n-1}:=\sum_{j=1}^{n-1}\sqrt{c_j}.
  \]
  For $n\ge2$, the gap between successive approximants satisfies
  \[
    \e^{d_T(K_n,K_{n-1})}-1
    \le\frac{4\cos^2(\pi/(n+1))}{S_{n-1}^2}.
  \]
  If $\sum_{j\ge1}\sqrt{c_j}=\infty$, then $K_n\to K_\infty\in\cK_0^d$
  and, for every terminal set $T$ and $n\ge2$,
  \[
    d_T(P_{1:n}(T),K_\infty)
    \le d_T(K_n,K_{n-1})\le\frac{4}{S_{n-1}^2}.
  \]
  If $r_j\B^d\subset L_j\subset\kappa r_j\B^d$ for all $j\ge1$,
  with $r_j>0$ and a fixed $\kappa\ge1$, then the standard
  approximants converge if and only if $\sum_jr_j=\infty$.
\end{introtheorem}

\Cref{cor:variable-bound} establishes the gap estimate of
\Cref{thm:intro-three} and shows that its constant is sharp for each
$n$, even for centred balls. The uniform error bound then follows from
\Cref{thm:extremal-criterion}. The criterion under uniform shape
bounds is proved in \Cref{thm:uniform-shape-seidel-stern}. By
\Cref{cor:universal-adjacent}, divergence of $\sum_j\sqrt{c_j}$ is
necessary and sufficient to guarantee convergence for every sequence
with those adjacent constants.

Without uniform shape bounds, there are origin-symmetric ellipses
whose Minkowski partial sums exhaust the plane but whose parity
limits are distinct, extending the segment example of
\cite[Example~4.6]{Molchanov2015}. The ellipses can be chosen so that
their centred inradii sum to infinity
(\Cref{thm:inradius-counterexample}(ii)). Thus the continued fraction
converges for the inscribed centred balls and diverges for the
ellipses themselves. Two sequences can also have
identical Minkowski sums on every consecutive block of even length
while only one of the two continued fractions converges
(\Cref{cor:identical-even-block-sums}).

Section~\ref{sec:preliminaries} introduces the Thompson metric.
Sections~\ref{sec:constant} and~\ref{sec:quadratic-bodies} treat
constant coefficients and the solution map of \eqref{eq:KL-first}.
Section~\ref{sec:iter-vari-maps} gives convergence criteria and rates
for variable coefficients. Section~\ref{sec:examples} presents
examples and counterexamples. Appendix~\ref{app:homothetic} gives
an exact formula for the Thompson distance between any two standard
approximants when the coefficients are positive dilates of a fixed body.

\section{Polarity and the Thompson metric}
\label{sec:preliminaries}

Let $\cK_0^d$ denote the family of compact convex sets
$K\subset\R^d$ such that $0\in\inte K$.  The Euclidean unit ball is
denoted by $\B^d$, and $\Sph^{d-1}$ is the Euclidean unit sphere.
For a set $K\subset\R^d$ containing the origin, define its \emph{polar} by
\[
  K^\circ:=\{y\in\R^d:\langle x,y\rangle\le1\text{ for all }x\in K\}.
\]
Polarity reverses inclusion and $(GK)^\circ=(G^\top)^{-1}K^\circ$
for every $G\in\GL(d)$. In particular, $(aK)^\circ=a^{-1}K^\circ$
for $a\ne0$. If $K$ is closed and convex, then $(K^\circ)^\circ=K$
by the bipolar theorem. The support and radial functions of $K$ are
\[
  h_K(u):=\sup_{x\in K}\langle x,u\rangle,\qquad
  \rho_K(u):=\sup\{r\ge0:ru\in K\},\qquad u\ne0,
\]
with $h_K(0)=0$. Both functions may take the value $+\infty$.
For $K\in\cK_0^d$, $h_{K^\circ}(u)=1/\rho_K(u)$ for $u\ne0$.

For nonempty compact convex sets $K,M$, we write
\[
  \|K\|:=\max_{x\in K}\|x\|=\|h_K\|_\infty,\qquad
  d_H(K,M)=\|h_K-h_M\|_\infty.
\]
Here $d_H$ denotes the Hausdorff distance, and all uniform norms of
support functions are taken on $\Sph^{d-1}$. For background on
support functions, polarity and the Hausdorff metric, see
\cite{Schneider2014}.

Following Thompson \cite{Thompson1963}, we define the
\emph{Thompson distance} between $K,M\in\cK_0^d$ by
\begin{displaymath}
  d_T(K,M)
  :=\inf\{\lambda\ge0:\e^{-\lambda}M\subset K\subset\e^\lambda M\}.
\end{displaymath}
The infimum is attained by continuity under dilation. Equivalently,
\begin{displaymath}
  d_T(K,M)
  =\log \max\left\{
    \max_{u\in\Sph^{d-1}}\frac{h_K(u)}{h_M(u)},
    \max_{u\in\Sph^{d-1}}\frac{h_M(u)}{h_K(u)}
  \right\}
  =\|\log h_K-\log h_M\|_\infty.
\end{displaymath}
Thus $d_T$ and $d_H$ induce the same topology on $\cK_0^d$.
Indeed, uniform convergence of support functions to $h_K$ on the
sphere is equivalent to uniform convergence of their logarithms
to $\log h_K$, since $\min_{\Sph^{d-1}}h_K>0$.

\begin{lemma}
 \label{lem:polarity-isometry}\label{lem:linear-covariance}
 For all $K,M\in\cK_0^d$ and $G\in\GL(d)$,
 \begin{displaymath}
   d_T(GK,GM)=d_T(K,M)=d_T(K^\circ,M^\circ).
 \end{displaymath}
\end{lemma}
\begin{proof}
  For $a>0$, the inclusion $K\subset aM$ is equivalent both to
  $GK\subset aGM$ and to $M^\circ\subset aK^\circ$. Thus the same
  dilation factors give all three distances.
\end{proof}

For general background on the Thompson metric, see
\cite[Section~2.1]{LemmensNussbaum2012}.

\begin{lemma}
  \label{lem:metric-comparison}
  Suppose that $K,M\in\cK_0^d$ and $r\B^d\subset K,M\subset R\B^d$
  for some $0<r\le R<\infty$. Then
  \begin{equation}
    \log\left(1+\frac{d_H(K,M)}{R}\right)
    \le d_T(K,M)
    \le\log\left(1+\frac{d_H(K,M)}{r}\right).
    \label{eq:H-by-T}
  \end{equation}
\end{lemma}
\begin{proof}
  Put $\delta=d_H(K,M)$ and $t=d_T(K,M)$. On $\Sph^{d-1}$,
  \begin{displaymath}
    h_K\le h_M+\delta\le(1+\delta/r)h_M,
    \qquad h_K-h_M\le(\e^t-1)h_M\le R(\e^t-1).
  \end{displaymath}\ignorespaces
  Interchanging $K$ and $M$ gives $\e^t\le1+\delta/r$ and
  $\delta\le R(\e^t-1)$, proving both inequalities.
\end{proof}

For $A,B\in\cK_0^d$ with $A\subset B$, define the order interval
\begin{displaymath}
  [A,B]:=\{K\in\cK_0^d:A\subset K\subset B\}.
\end{displaymath}

\begin{proposition}
  \label{prop:order-interval}
  For all $A,B\in\cK_0^d$ with $A\subset B$, the metric space
  $([A,B],d_T)$ is complete, and the Thompson and Hausdorff metrics
  induce the same topology on $[A,B]$.  Moreover, the diameter of
  $[A,B]$ in the Thompson metric equals $d_T(A,B)$.
\end{proposition}
\begin{proof}
  Choose $r,R>0$ such that $r\B^d\subset A\subset B\subset R\B^d$.
  The metric equivalence follows from \Cref{lem:metric-comparison}.
  By the Blaschke selection theorem
  \cite[Theorem~1.8.7]{Schneider2014}, $[A,B]$ is Hausdorff-compact.
  It is therefore compact, hence complete, in the Thompson metric.

  Let $t:=d_T(A,B)$.  Since $A\subset B$, one has $B\subset\e^t A$.
  If $K,M\in[A,B]$, then
  \begin{displaymath}
    K\subset B\subset\e^t A\subset\e^t M,
    \qquad
    M\subset B\subset\e^t A\subset\e^t K.
  \end{displaymath}
  Thus $d_T(K,M)\le t$, with equality for $K=A$ and $M=B$.
\end{proof}

Throughout the paper, we write
\begin{equation}
  \label{eq:D-def}
  D(K,M):=\e^{d_T(K,M)}-1
  =\max_{u\in\Sph^{d-1}}
    \frac{|h_K(u)-h_M(u)|}{\min\{h_K(u),h_M(u)\}}.
\end{equation}

\section{Continued fractions with constant coefficients}
\label{sec:constant}

\subsection{A contraction estimate}
\label{sec:contraction-estimate}

Fix $L\in\cK_0^d$ and define the map $P_L:\cK_0^d\to\cK_0^d$ by
\begin{equation}
  \label{eq:PL-def}
  P_L(K):=(K+L)^\circ, \qquad K\in \cK_0^d.
\end{equation}
The formula extends to all closed convex sets $K$ and $L$ containing
the origin. In particular, $P_L(\{0\})=L^\circ$ and
$P_L(\R^d)=\{0\}$. The map reverses inclusion, so for $M\subset K$ we have
\begin{equation}
  \label{eq:PL-inlc-rev}
  P_L(M) = (M+L)^\circ \supset (K+L)^\circ = P_L(K).
\end{equation}
For $L\in\cK_0^d$, the map $P_L$ is nonexpansive in the Thompson
metric. Indeed, for $K,M\in\cK_0^d$ and $a\ge1$, $K\subset aM$
implies $K+L\subset a(M+L)$, and polarity is an isometry.
The next lemma gives a strict contraction under a size constraint.
The linear estimate also follows from the translation theorem of
Lawson and Lim \cite[Theorem~2.6]{LawsonLim2012} applied to the
cone of strictly positive continuous functions on $\Sph^{d-1}$.

\begin{lemma}
  \label{lem:one-step}
  Let $K,L,M\in\cK_0^d$, and suppose that $K,M\subset c^{-1}L$ for some $c>0$.
  Then
  \begin{equation}
    d_T(P_L(K),P_L(M))
    \le\frac{1}{1+c}d_T(K,M),
    \label{eq:one-step-linear}
  \end{equation}
  and the factor $(1+c)^{-1}$ is sharp. More precisely, with
  $g_c(t):=\log((1+c)/(c+\e^{-t}))$,
  \begin{equation}
    d_T(P_L(K),P_L(M))\le g_c(d_T(K,M)).
    \label{eq:one-step-g}
  \end{equation}
  Equality in \eqref{eq:one-step-g} is possible for every input
  distance.
\end{lemma}
\begin{proof}
  Put $t=d_T(K,M)$. In a fixed unit direction $u$ let $a$ be the
  larger and $b$ the smaller of $h_K(u)$ and $h_M(u)$, and put
  $\ell=h_L(u)$. Since $b\ge\e^{-t}a$ and $\ell\ge ca$,
  \begin{displaymath}
    \frac{a+\ell}{b+\ell}
    \le\frac{1+\ell/a}{\e^{-t}+\ell/a} \le\frac{1+c}{\e^{-t}+c}.
  \end{displaymath}\ignorespaces
  Taking the supremum and using the polarity isometry proves
  \eqref{eq:one-step-g}.
  Since $g_c(0)=0$ and $g_c'(t)=(1+c\e^t)^{-1}\le(1+c)^{-1}$, we also
  obtain \eqref{eq:one-step-linear}. The balls $L=\B^d$,
  $K=c^{-1}\B^d$ and $M=\e^{-t}K$ attain \eqref{eq:one-step-g} for
  every $t\ge0$. Letting $t\downarrow0$ gives sharpness of the linear
  factor.
\end{proof}

If $L_1,L_2\in\cK_0^d$ and $cL_2^\circ\subset L_1$ for some $c>0$, then
$P_{L_2}(K)\subset L_2^\circ\subset c^{-1}L_1$ for every
$K\in\cK_0^d$. Keeping track of both steps gives the following
sharper estimate. For each $c\ge0$, define
\begin{equation}
  \label{eq:beta-c-def}
  \beta(c):=\left(\frac{\sqrt{4+c}-\sqrt c}{2}\right)^2
  =\exp\!\left(-2\operatorname{arsinh}\!\left(\frac{\sqrt c}{2}\right)\right).
\end{equation}

\begin{lemma}
  \label{lem:two-steps}
  If $L_1,L_2\in\cK_0^d$ satisfy $cL_2^\circ\subset L_1$ for some
  $c>0$, then for all $K,M\in\cK_0^d$,
  \begin{equation}
    D(P_{L_1}\circ P_{L_2} (K), P_{L_1}\circ P_{L_2} (M))
    \le\frac{D(K,M)}{\bigl(\sqrt{1+c}+\sqrt{c(1+D(K,M))}\bigr)^2}.
    \label{eq:two-step-distortion}
  \end{equation}
  Equivalently,
  \begin{displaymath}
    \tanh(d_T(P_{L_1}\circ P_{L_2} (K), P_{L_1}\circ P_{L_2} (M))/4)
    \le\beta(4c)\tanh(d_T(K,M) /4).
  \end{displaymath}\ignorespaces
  The bound is sharp for every $D(K,M)\ge0$, and $\beta(4c)$ is the
  sharp Thompson Lipschitz factor under the given inclusion.
\end{lemma}
\begin{proof}
  Write $t=d_T(K,M)$ and let $t'$ be the distance between the
  two-step transforms of $K$ and $M$. Put $s=\e^{t/2}$,
  $a=\sqrt{1+c}$ and $b=\sqrt c$. For $x>0$ set $f(x)=c+(1+x)^{-1}$.
  Then
  \begin{equation}
    \label{eq:R-f}
    \frac{f(x)}{f(s^2x)}
    =1+\frac{s^2-1}{(1+x)(a^2/x+b^2s^2)}
    \le 1+\frac{s^2-1}{(a+bs)^2}
    =\left(\frac{as+b}{a+bs}\right)^2=:R.
  \end{equation}
  The inequality follows from Cauchy--Schwarz, with equality at $x=a/(bs)$.
  The last identity uses $a^2-b^2=1$. Note that $R\ge1$.

  For $y\in\partial L_2^\circ$ we have $h_{L_2}(y)=1$, so the ray
  through $y$ meets the boundary of $(L_2+K)^\circ$ at $r_Ky$, where
  $r_K=(1+h_K(y))^{-1}$. Define $r_M$ similarly.
  Since $h_M(y)\le s^2h_K(y)$ and $f$ is
  decreasing, \eqref{eq:R-f} gives
  \[
    c+r_K=f(h_K(y))\le Rf(h_M(y))=R(c+r_M).
  \]
  Thus $r_K\le (R-1)c+Rr_M$. Since $cy\in L_1$, the set
  $(R-1)L_1+R(L_2+M)^\circ$ contains the segment from $0$ to
  $((R-1)c+Rr_M)y$, and hence contains $r_Ky$. Applying this on every
  ray gives $(R-1)L_1+R(L_2+M)^\circ\supset (L_2+K)^\circ$. Adding
  $L_1$ gives
  \[
    L_1+(L_2+K)^\circ\subset R(L_1+(L_2+M)^\circ).
  \]
  Interchanging $K$ and $M$ gives the reverse comparison. Polarity is a
  Thompson isometry, so $\e^{t'}\le R$. Since $s^2-1=D(K,M)$, the
  first expression for $R$ in \eqref{eq:R-f} gives
  \eqref{eq:two-step-distortion}.  The second expression gives the
  equivalent bound
  \[
    \tanh(t'/4)\le\frac{\sqrt R-1}{\sqrt R+1}
    =\frac{a-b}{a+b}\,\frac{s-1}{s+1}
    =\beta(4c)\tanh(t/4),
  \]
  since $(a-b)/(a+b)=(a+b)^{-2}=\beta(4c)$. By concavity of
  $\tanh$ on $[0,\infty)$,
  \[
    \beta(4c)\tanh(t/4)\le\tanh(\beta(4c)t/4),
  \]
  whence $t'\le\beta(4c)t$.

  Finally, take $L_2=\B^d$, $L_1=c\B^d$, $K=x\B^d$ and $M=s^2K$
  with $x=a/(bs)$. The two output radii are $1/f(x)$ and
  $1/f(s^2x)$, so $\e^{t'}=R$ for every $t\ge0$. Letting
  $t\downarrow0$ in the resulting equality
  $\tanh(t'/4)=\beta(4c)\tanh(t/4)$ gives $t'/t\to\beta(4c)$.
\end{proof}

\subsection{Convergence of \texorpdfstring{$K_n$}{the approximants}}
\label{sec:conv-iter}

For $L\in\cK_0^d$, define
\begin{equation}
  c_L
  :=\max\{c>0:cL^\circ\subset L\}.
 \label{eq:cL}
\end{equation}
In fact, $c_L=r^2$, where $r=\min_{u\in\Sph^{d-1}}h_L(u)>0$ is the
centred inradius of $L$. Indeed, since $L^\circ\subset r^{-1}\B^d$, we have
$r^2L^\circ\subset r\B^d\subset L$. Choose a unit vector $v$ with
$h_L(v)=r$. Then $v/r\in L^\circ$, and $c_L v/r\in L$ forces
$c_L\le r^2$.

\begin{theorem}
  \label{thm:fixed-convergence}
  Let $L$ be a compact convex set containing the origin. Then
  $0\in\inte L$ if and only if the iteration
  \begin{displaymath}
    K_{n+1}=P_L(K_n)=(K_n+L)^\circ,\qquad n\ge0,
  \end{displaymath}\ignorespaces
  converges in the Hausdorff metric for every $K_0\in\cK_0^d$.
  When this holds, the iterates converge in both the Thompson and
  Hausdorff metrics from every compact convex set $K_0$ containing
  the origin. Their common limit is the unique $K_L\in\cK_0^d$
  satisfying
  \begin{equation}
    K_{L}=(K_{L}+L)^\circ,
    \qquad\text{equivalently,}\qquad
    K_{L}^\circ=K_{L}+L.
    \label{eq:geometric-quadratic}
  \end{equation}\ignorespaces
  Uniformly over all such $K_0$, for $n\ge2$ we have
  \begin{align}
    d_T(K_n,K_L)&\le\log(1+E_n),\label{eq:fixed-T-rate}\\
    d_H(K_n,K_L)&\le\|L^\circ\|E_n,\label{eq:fixed-H-rate}
  \end{align}
  where
  \begin{displaymath}
    E_n:=\beta(c_L)^{n-1}/(1-\beta(c_L)).
  \end{displaymath}\ignorespaces
  The exponential base $\beta(c_L)$ is sharp, already for centred balls.
\end{theorem}
\begin{proof}
  Suppose $0\in\inte L$. Set $r=\sqrt{c_L}$, $\beta=\beta(c_L)$
  and $s=\sqrt\beta$, so that $s(r+s)=1$. Write $Q:=r^{-1}L$.
  The inclusion $c_LL^\circ\subset L$ gives $Q^\circ\subset Q$.
  Consider the order interval $I=[sQ^\circ,sQ]$. If $K\in I$, then
  \[
    (r+s)Q^\circ\subset K+L\subset(r+s)Q.
  \]
  Taking polars and using $(r+s)^{-1}=s$ gives $P_L(K)\in I$.
  Moreover, $K\subset(s/r)L$ for every $K\in I$, so
  \eqref{eq:one-step-linear} makes $P_L$ a contraction on $I$ with
  factor $(1+r/s)^{-1}=\beta$. The interval is complete by
  \Cref{prop:order-interval}, so the Banach fixed point theorem yields
  a fixed point $F\in I$ satisfying $F^\circ=F+L$. Since $Q^\circ=rL^\circ$,
  $sr=1-\beta$ and $s/r=\beta/(1-\beta)$, the bounds on $F$ read
  \begin{equation}\label{eq:F-K-inclusion}
    (1-\beta)L^\circ\subset F\subset\frac{\beta}{1-\beta}L.
  \end{equation}
  For arbitrary $K\in\cK_0^d$, put $m=\min\{h_K,h_F\}$ pointwise.
  By \eqref{eq:F-K-inclusion},
  \[
    h_L\ge(\beta^{-1}-1)h_F\ge(\beta^{-1}-1)m,
    \qquad m+h_L\ge m/\beta.
  \]
  Thus the polarity isometry and \eqref{eq:D-def} give
  \begin{equation}
    \label{eq:D-two-F}
    D(P_L(K),F)
    =D(K+L,F+L)
    =\sup_{u\in\Sph^{d-1}}\frac{|h_K(u)-h_F(u)|}{m(u)+h_L(u)}
    \le\beta D(K,F).
  \end{equation}
  In particular, $F$ is the unique fixed point in $\cK_0^d$.

  For the uniform bound, put $q=(1-\beta)^{-1}$. If $K_0$ is compact
  and convex and contains the origin, then $K_1\in\cK_0^d$ and
  $K_1\subset L^\circ\subset qF$ by \eqref{eq:F-K-inclusion}.
  Since $qF+L\subset q(F+L)$,
  \[
    q^{-1}F\subset P_L(qF)\subset K_2\subset L^\circ\subset qF.
  \]
  Hence $D(K_2,F)\le q-1$. Iterating \eqref{eq:D-two-F} for $n\ge2$
  gives
  \[
    D(K_n,F)\le\beta^{n-2}(q-1)
    =\frac{\beta^{n-1}}{1-\beta}=E_n,\qquad n\ge2.
  \]
  This proves \eqref{eq:fixed-T-rate}. Since $K_n,F\subset L^\circ$,
  \eqref{eq:H-by-T} gives \eqref{eq:fixed-H-rate} as well.

  For sharpness, take $L=r\B^d$ and $K_0=\{0\}$. Then $F=s\B^d$
  and $K_n=x_n\B^d$, where $x_{n+1}=(r+x_n)^{-1}$. Since
  $s=(r+s)^{-1}$ and $x_0\ne s$, the errors are nonzero and
  \[
    \frac{|x_{n+1}-s|}{|x_n-s|}=s x_{n+1}\longrightarrow s^2=\beta.
  \]
  Here $|x_n-s|=d_H(K_n,F)$. The Thompson errors
  $|\log(x_n/s)|\sim |x_n-s|/s$ have the same exponential base.

  Finally, suppose $0\in\partial L$ and choose a unit vector $u$
  with $h_L(u)=0$. If $tu\in K\subset\{x:\langle x,u\rangle\le t\}$
  for some $t>0$, the same inclusions hold for $K+L$. Taking polars
  gives
  \[
    t^{-1}u\in P_L(K)\subset\{x:\langle x,u\rangle\le t^{-1}\}.
  \]
  Starting from $K_0=2\B^d$, the support values $h_{K_n}(u)$
  therefore alternate between $2$ and $1/2$, ruling out Hausdorff
  convergence.
\end{proof}

For comparison, suppose $0\in\inte L$. By order reversal, every
orbit lies in $J=[P_L(L^\circ),L^\circ]$ from the second step
onwards. This interval also contains $K_L$. By
\Cref{prop:order-interval}, polarity and the definition of $c_L$,
\[
  \diam_T J=d_T(L+L^\circ,L)=\log(1+c_L^{-1}).
\]
For $K,M\in J$, \eqref{eq:one-step-g} gives
\[
  D(P_L(K),P_L(M))
  \le\frac{D(K,M)}{1+c_L+c_LD(K,M)}
  \le\frac{D(K,M)}{1+c_L}.
\]
Iterating from $D(K_2,K_L)\le c_L^{-1}$ and using \eqref{eq:H-by-T}
gives
\[
  d_H(K_n,K_L)\le\frac{\|L^\circ\|}{c_L(1+c_L)^{n-2}},\qquad n\ge2.
\]
Writing $\beta=\beta(c_L)$ and using $c_L=(1-\beta)^2/\beta$, we see
that the ratio of the bound in \eqref{eq:fixed-H-rate} to this bound is
$(1-\beta)[1-\beta(1-\beta)]^{n-2}$.

For a constant compact convex coefficient $L$, earlier sufficient
conditions for convergence include $\B^d\subset L$, or
$r\B^d\subset L$ with $0<r<1$ and $\|L\|<r/(1-r)$, see
\cite[Theorem~4.1]{Molchanov2015}. For the first case, see also
\cite[Proposition~4]{MR3837277}. \Cref{thm:fixed-convergence} covers
both cases and allows any compact convex terminal set containing
the origin.

\begin{example}
  \label{cor:constant-ball}
  If $L=r\B^d$ with $r>0$, then the continued fraction converges to
  the ball of radius
  \begin{equation}\label{def:varphi-ball}
    \varphi(r)=\tfrac 12 \big(\sqrt{r^2+4}-r\big).
  \end{equation}
  Indeed, $\varphi(r)$ is the unique positive root of $x^{-1}=x+r$.
\end{example}

\subsection{Affine polarity-type equations}
\label{sec:affine-polarity}

Reem and Reich \cite[Theorem~1.1]{ReemReich2018} studied the
equation $K=(GK)^\circ$ for $G\in\GL(d)$. Depending on $G$, it may
have a unique solution, several solutions or no solution in
$\cK_0^d$. Adding a term $L\in\cK_0^d$ gives a unique attracting
fixed point for every invertible $G$.

Let $L\in\cK_0^d$, and define
\begin{equation*}
  P_{G,L}(K):=(G(K+L))^\circ=(G^\top)^{-1}(K+L)^\circ.
\end{equation*}
Put
\begin{equation}
  c_{G,L}:=\max\{c>0:c(GL)^\circ\subset L\}.
  \label{eq:affine-c}
\end{equation}
The constant $c_{G,L}$ is positive.

\begin{theorem}
  \label{thm:affine-fixed}
  For every $G\in\GL(d)$ and $L,K_0\in\cK_0^d$, the iteration
  $K_{n+1}=P_{G,L}(K_n)$ converges in the Thompson and
  Hausdorff metrics to a convex body $K_{G,L}\in\cK_0^d$.  This body
  is the unique solution of
  \begin{equation}
    K_{G,L}=(G(K_{G,L}+L))^\circ,
    \qquad\text{equivalently,}\qquad
    K_{G,L}^\circ=G(K_{G,L}+L).
    \label{eq:affine-quadratic}
  \end{equation}
\end{theorem}
\begin{proof}
  The map $P_{G,L}=(G^\top)^{-1}\circ P_L$ reverses inclusion, and
  every image is contained in $B:=(GL)^\circ$. Hence
  $[P_{G,L}(B),B]$ is invariant and contains every orbit from its
  second step onwards. Since $c_{G,L}B\subset L$ and $(G^\top)^{-1}$
  is a Thompson isometry, \eqref{eq:one-step-linear} yields, for
  all $K,M$ in this interval,
  \begin{displaymath}
    d_T(P_{G,L}(K),P_{G,L}(M))\le(1+c_{G,L})^{-1}d_T(K,M).
  \end{displaymath}\ignorespaces
  By \Cref{prop:order-interval}, this interval is complete and the
  two metrics induce the same topology on it. The Banach fixed point
  theorem now gives convergence in both metrics to the unique fixed
  point, since every fixed point belongs to the interval. Taking
  polars gives the second identity in \eqref{eq:affine-quadratic}.
\end{proof}

\section{The fixed-point map and quadratic irrational bodies}
\label{sec:quadratic-bodies}

\subsection{The fixed-point map}
\label{sec:fixed-point-map}

Define the \emph{fixed-point map} $\Phi:\cK_0^d\to\cK_0^d$ by
\begin{displaymath}
  \Phi(L):=K_L,
\end{displaymath}
where $K_L$ is the unique solution of \eqref{eq:geometric-quadratic}.
We first describe the range of $\Phi$ in terms of Minkowski summands.

\begin{definition}
  The image of $\cK_0^d$ under $\Phi$ is denoted by
  $\cQ_0^d :=\Phi(\cK_0^d)$.  Any body $K\in\cQ_0^d$ is called a
  \emph{quadratic irrational body}.
\end{definition}

Equivalently, $K\in\cQ_0^d$ if and only if $K^\circ=K+L$ for some
$L\in\cK_0^d$. We call $L$ the \emph{generator} of $K$.
The term \emph{quadratic irrational body} is motivated by the
scalar equation $x^{-1}=x+a$ defining $\varphi(a)$ in
\eqref{def:varphi-ball}. For a positive integer $a$, its positive
root is the quadratic irrational with constant continued-fraction
term $a$. Molchanov \cite[Example~4.7]{Molchanov2015} suggested
this analogy for limits of periodic continued fractions.

\begin{proposition}\label{prop:quadratic-range}
  The map $\Phi:\cK_0^d\to\cQ_0^d$ is a bijection, and its inverse
  reverses inclusion. Every $K\in\cQ_0^d$ is contained in
  $\inte\B^d$, and $\lambda K\in\cQ_0^d$ for $0<\lambda\le1$.
\end{proposition}
\begin{proof}
  For $K\in\cQ_0^d$, the identity $K^\circ=K+L$ determines $L$
  uniquely by $h_L=h_{K^\circ}-h_K$. Thus $\Phi$ is bijective.
  As $K$ increases under inclusion, $h_{K^\circ}$ decreases
  and $h_K$ increases, so $\Phi^{-1}$ reverses inclusion.
  Since $0\in\inte L$, we have $\eps K\subset L$ for some $\eps>0$. Hence
  $(1+\eps)K\subset K^\circ$, so $(1+\eps)\|x\|^2\le1$ for every
  $x\in K$. Thus $K\subset\inte\B^d$.  Finally, for $0<\lambda\le1$,
  \[
    (\lambda K)^\circ=\lambda^{-1}(K+L)
    =\lambda K+\lambda^{-1}\bigl((1-\lambda^2)K+L\bigr).
  \]
  The second summand belongs to $\cK_0^d$, so
  $\lambda K\in\cQ_0^d$.
\end{proof}

\begin{proposition}
  Suppose that $d\ge2$. There exist $L_0,L_1\in\cK_0^d$ such that
  $L_1\subset\inte L_0$, while $\Phi(L_0)$ and $\Phi(L_1)$ are
  incomparable under inclusion. In particular, $\Phi$ does not
  reverse inclusion.
\end{proposition}
\begin{proof}
  Choose orthogonal unit vectors $e_1,e_2$ and put
  \[
    C:=\B^d+\tfrac12e_1,\qquad
    D:=2\B^d+\tfrac12e_1+e_2.
  \]
  Then $C\subset D$, and their boundaries touch only at
  $\tfrac12e_1-e_2$. In particular,
  \[
    h_D(u)-h_C(u)=1+\langle u,e_2\rangle>0
    \qquad\text{for }u\in\Sph^{d-1}\setminus\{-e_2\}.
  \]
  Since the point of contact does not lie on the ray in direction
  $-e_2$, we have $\rho_C(-e_2)<\rho_D(-e_2)$ and hence
  $h_{C^\circ}(-e_2)>h_{D^\circ}(-e_2)$.
  By \Cref{thm:smooth-abundance}, choose $t>0$ sufficiently small
  that $tC,tD\in\cQ_0^d$, with generators $L_0$ and $M$,
  respectively. Then
  \[
    h_{L_0}-h_M
    =t^{-1}(h_{C^\circ}-h_{D^\circ})+t(h_D-h_C)>0
  \]
  on $\Sph^{d-1}$, since both summands are nonnegative and never
  vanish simultaneously. Thus $M\subset\inte L_0$.

  For $0<\lambda<1$, the proof of \Cref{prop:quadratic-range}
  gives the generator of $\lambda tD$ as
  \[
    M_\lambda=(\lambda^{-1}-\lambda)tD+\lambda^{-1}M.
  \]
  Since $M_\lambda\to M$ in the Hausdorff metric as $\lambda\uparrow1$,
  we may choose $\lambda\in(1/3,1)$ sufficiently close to $1$ that
  $M_\lambda\subset\inte L_0$. However,
  \[
    h_{\lambda D}(-e_2)=\lambda<1=h_C(-e_2),
    \qquad
    h_{\lambda D}(e_2)=3\lambda>1=h_C(e_2).
  \]
  Thus $\Phi(L_0)=tC$ and $\Phi(M_\lambda)=\lambda tD$ are
  incomparable. Take $L_1=M_\lambda$.
\end{proof}

\begin{theorem}
  \label{thm:solution-map-stability}
  For all $L,M\in\cK_0^d$,
  \begin{equation}
    d_T(\Phi(L),\Phi(M))\le d_T(L,M),
    \label{eq:solution-map-Lipschitz}
  \end{equation}
  and the inequality is sharp.
  Moreover, $\Phi$ is a homeomorphism from $\cK_0^d$ onto
  $\cQ_0^d$ in both the Thompson and Hausdorff topologies.
\end{theorem}
\begin{proof}
  Put $X=\Phi(L)$, $Y=\Phi(M)$ and
  $\lambda=\e^{d_T(X,Y)}$. Polarity preserves the Thompson distance.
  Hence, after interchanging $(X,L)$ and $(Y,M)$ if necessary, we
  can choose $u\in\Sph^{d-1}$ such that
  $h_{X^\circ}(u)=\lambda h_{Y^\circ}(u)$.
  Since $X\subset\lambda Y$, we obtain
  \[
    h_L(u)=h_{X^\circ}(u)-h_X(u)
    \ge\lambda\bigl(h_{Y^\circ}(u)-h_Y(u)\bigr)
    =\lambda h_M(u).
  \]
  Thus $d_T(L,M)\ge\log\lambda=d_T(X,Y)$.  For sharpness, recall that
  $\Phi(r\B^d)=\varphi(r)\B^d$, where $\varphi(r)\sim r^{-1}$ as
  $r\to\infty$.  Hence, for any fixed $a>1$,
  \[
    d_T(\Phi(r\B^d),\Phi(ar\B^d))
    =\log\frac{\varphi(r)}{\varphi(ar)}
    \to\log a=d_T(r\B^d,ar\B^d).
  \]
  Since $d_T$ and $d_H$ induce the same topology on $\cK_0^d$,
  \eqref{eq:solution-map-Lipschitz} gives continuity of $\Phi$ in both
  metrics. Continuity of the inverse follows from
  $h_{\Phi^{-1}(K)}=h_{K^\circ}-h_K$ and continuity of polarity.
\end{proof}

\begin{proposition}
  \label{cor:symmetry-inheritance}
  For $g\in O(d)$ and $L\in\cK_0^d$, we have $gL=L$ if and
  only if $g\Phi(L)=\Phi(L)$. In particular, $\Phi$ preserves
  origin symmetry and unconditional symmetry in both directions.
\end{proposition}
\begin{proof}
  For orthogonal $g$, $(gK_L)^\circ=g(K_L^\circ)=gK_L+gL$.  By
  uniqueness, $\Phi(gL)=g\Phi(L)$. The equivalence now follows from
  injectivity of $\Phi$.
\end{proof}

If $\Phi(L)=tL$ for some $t>0$, then $L^\circ=t(t+1)L$, so
$M:=\sqrt{t(t+1)}L$ satisfies $M=M^\circ$. For $x\in M$,
this gives $\|x\|^2\le1$. Thus $M\subset\B^d$, and polarity
gives the reverse inclusion. Hence $\Phi(L)$ is a positive multiple
of $L$ precisely for centred Euclidean balls.

\begin{proposition}\label{prop:Phi-polar-duality}
  For every $L\in\cK_0^d$,
  \begin{equation}\label{eq:Phi-polar-bound}
    \Phi(L)\subset \tfrac 12 \big(3-\sqrt5\big)\,\Phi(L^\circ)^\circ.
  \end{equation}
  The constant $\tfrac 12 (3-\sqrt5)$ is sharp.
\end{proposition}
\begin{proof}
  For $x\in\Phi(L)$ and $y\in\Phi(L^\circ)$, set $a=h_L(x)$ and
  $b=h_{L^\circ}(y)$. Since $\Phi(L)^\circ=\Phi(L)+L$,
  $\|x\|^2+a\le h_{\Phi(L)^\circ}(x)\le1$. Likewise,
  $\|y\|^2+b\le1$. Hence
  \begin{displaymath}
    \langle x,y\rangle\le\sqrt{(1-a)(1-b)}\le1-\sqrt{ab},
  \end{displaymath}\ignorespaces
  where the last inequality follows from $a+b\ge2\sqrt{ab}$.
  Also $y\in bL$, so $\langle x,y\rangle\le b h_L(x)=ab$.
  Consequently, putting $t=\sqrt{ab}$,
  \begin{displaymath}
    \langle x,y\rangle
    \le\min\{t^2,1-t\}
    \le\tfrac 12 \big(3-\sqrt5\big).
  \end{displaymath}
  This proves \eqref{eq:Phi-polar-bound}. Taking $L=\B^d$ gives
  equality, since $\varphi(1)^2=(3-\sqrt5)/2$.
\end{proof}

Note that the coefficient $(3-\sqrt{5})/2$ is the reciprocal of the
square of the golden ratio $(1+\sqrt{5})/2$.

\subsection{Smooth summands and approximation by smooth quadratic
  irrational bodies}
\label{sec:smooth-summ-curv}

We next describe smooth quadratic irrational bodies.
Assume $d\ge2$.  For a $C^2$ function $h$ on $\Sph^{d-1}$, define its
curvature-radius matrix by
\begin{equation*}
  \mathcal R_h(u)
  =\nabla_{\Sph^{d-1}}^2h(u)+h(u)\Id_{u^\perp},
  \qquad u\in\Sph^{d-1}.
\end{equation*}
A body $K$ is of class $C^2_+$ when $h_K$ is of class $C^2$ and
$\mathcal R_{h_K}(u)$ is positive definite for every $u$.  The
support-function criterion (see \cite[Section~2.5]{Schneider2014})
says that a $C^2$ function is the support function of a compact convex
set if and only if its curvature-radius matrix is positive
semidefinite.

\begin{proposition}
  \label{prop:smooth-summand}
  Let $K\in\cK_0^d$ be of class $C^2_+$, and put $g:=h_{K^\circ}-h_K$.
  Then $K\in\cQ_0^d$ if and only if $g(u)>0$ and the matrix
  $\mathcal R_{h_{K^\circ}}(u)-\mathcal R_{h_K}(u)$ is positive
  semidefinite for every $u\in\Sph^{d-1}$. When these conditions
  hold, $\Phi^{-1}(K)$ is of class $C^2_+$ whenever the matrix
  inequality is strict.
\end{proposition}
\begin{proof}
  Polarity preserves the class of $C^2_+$ bodies in $\cK_0^d$, see
  \cite[pp.~120--121]{Schneider2014}. By definition,
  $K\in\cQ_0^d$ exactly when $g$ is the support function of a body
  containing the origin in its interior. By the support-function
  criterion, this is equivalent to $g>0$ and positive semidefiniteness
  of $\mathcal R_g=\mathcal R_{h_{K^\circ}}-\mathcal R_{h_K}$.
  If $\mathcal R_g$ is positive definite, the generator is of
  class $C^2_+$.
\end{proof}

\begin{theorem}\label{thm:smooth-abundance}
Let $d\ge2$ and let $K\in\cK_0^d$ be of class $C^2_+$. Put $R=\|K\|$ and
\[
 \mu(K)=\min_{u,v\in\Sph^{d-1},\,u\perp v}
 \frac{\langle\mathcal R_{h_{K^\circ}}(u)v,v\rangle}
 {\langle\mathcal R_{h_K}(u)v,v\rangle}.
\]
For $\lambda>0$, we have $\lambda K\in\cQ_0^d$ exactly when $0<\lambda<1/R$ and
$\lambda^2\le\mu(K)$. Within this range the generator is of class
$C^2_+$ exactly when $\lambda^2<\mu(K)$. In particular, every
sufficiently small positive $\lambda$ gives a body in $\cQ_0^d$ with
a generator of class $C^2_+$.
\end{theorem}
\begin{proof}
The support function of the prospective generator is
$\lambda^{-1}(h_{K^\circ}-\lambda^2 h_K)$.
Since $h_K\le R$ and $h_{K^\circ}\ge1/R$ on the sphere, with
simultaneous equality in a farthest direction,
$\min_{\Sph^{d-1}} h_{K^\circ}/h_K=1/R^2$.
The curvature-radius matrix of the prospective support function is positive
semidefinite exactly when $\lambda^2\le\mu(K)$ and positive
definite exactly when $\lambda^2<\mu(K)$. Apply
\Cref{prop:smooth-summand} and use $\mu(K)>0$ by compactness.
\end{proof}


Thus, up to a positive dilation, quadratic irrational bodies
approximate every body in $\cK_0^d$ while preserving any prescribed
orthogonal symmetry $g\in O(d)$ of that body. Put
\begin{displaymath}
  \cK_0^d(g):=\{K\in\cK_0^d:gK=K\}.
\end{displaymath}

\begin{corollary}
  \label{cor:smooth-dense}
  Let $g\in O(d)$. For every $K\in\cK_0^d(g)$ and $\eps>0$, there
  exist a body $C\in\cK_0^d(g)$ of class $C^2_+$ and a number
  $\lambda>0$ such that $d_H(C,K)<\eps$ and $\lambda C\in\cQ_0^d$.
\end{corollary}
\begin{proof}
  The smoothing operator $T_\delta$ of
  \cite[Theorem~3.4.1]{Schneider2014} commutes with orthogonal maps.
  The function $h_{T_\delta K}$ is smooth and $T_\delta K\to K$
  as $\delta\downarrow0$. Adding $\delta\B^d$ increases each
  eigenvalue of the curvature-radius matrix by $\delta$, making
  the matrix positive definite, see \cite[p.~185]{Schneider2014}.
  Thus, for small $\delta>0$, $C=T_\delta K+\delta\B^d$ belongs
  to $\cK_0^d(g)$, is of class $C^2_+$ and satisfies $d_H(C,K)<\eps$.
  Apply \Cref{thm:smooth-abundance} to $C$.
\end{proof}

The same approximation preserves all orthogonal symmetries of $K$
simultaneously, since the smoothing operator commutes with every
orthogonal map.

\begin{proposition}\label{prop:dilation-category}
Let $d\ge2$. The class
$\mathcal D=\{K\in\cK_0^d:\lambda K\in\cQ_0^d\text{ for some }\lambda>0\}$
is a dense meagre $F_\sigma$ subset of $\cK_0^d$.
No polytope in $\cK_0^d$ belongs to the relative closure of $\cQ_0^d$.
\end{proposition}
\begin{proof}
First, $\overline{\cQ_0^d}$ consists exactly of the $K\in\cK_0^d$ for which
$K^\circ=K+M$ with $M$ compact convex and $0\in M$. Indeed, for $K_i\in\cQ_0^d$
with $K_i\to K$ the support functions $h_{K_i^\circ}-h_{K_i}$ of the generators
converge uniformly to $h_{K^\circ}-h_K$. The limit is a nonnegative support
function. Conversely, for $0<t<1$,
\[
 (tK)^\circ=tK+t^{-1}\big(M+(1-t^2)K\big),
\]
and the second summand has $0$ in its interior. Take $t\uparrow1$.

If $r$ is the centred inradius of such a $K$ and $h_K(u)=r$ for a unit $u$, then
$K^\circ\subset r^{-1}\B^d$ and $u/r\in K^\circ$. Its exposed face at $u$ is the
singleton $\{u/r\}$. This face is the sum of the exposed faces of $K$ and $M$,
forcing the face of $K$ to be $\{ru\}$. A full-dimensional polytope has a
nearest facet to the origin, which contradicts this conclusion.

Consequently every $m\overline{\cQ_0^d}$, $m=1,2,\ldots$, is closed with empty
interior by the density of polytopes. The dilation identity above and
\Cref{prop:quadratic-range} give
\[
 \mathcal D=\bigcup_{m\ge1}m\overline{\cQ_0^d}.
\]
Indeed, $K/m\in\cQ_0^d$ for any $K\in\mathcal D$ and all sufficiently large
integers $m$. Conversely, $K/m\in\overline{\cQ_0^d}$ implies $K/(2m)\in\cQ_0^d$.
Density follows from \Cref{cor:smooth-dense}. Moreover, if $C_i\to P$ for a
polytope $P\in\cK_0^d$ and $\lambda_i C_i\in\cQ_0^d$, then $\lambda_i\to0$.
Indeed $\lambda_i\|C_i\|<1$, and a positive subsequential limit would put a
dilate of $P$ in $\overline{\cQ_0^d}$.
\end{proof}

\subsection{Extremal bodies and volume products}
\label{sec:Mahler}

\Cref{cor:smooth-dense} gives a transfer principle for functionals
invariant under positive dilations about the origin.

\begin{theorem}
  \label{thm:quadratic-transfer}
  Fix $g\in O(d)$. Let $f:\cK_0^d(g)\to\R$ be Hausdorff-continuous
  and invariant under positive dilations about the origin. Then
  \begin{displaymath}
    \inf_{K\in\cK_0^d(g)}f(K)
    =\inf_{K\in\cQ_0^d\cap\cK_0^d(g)}f(K),
    \qquad
    \sup_{K\in\cK_0^d(g)}f(K)
    =\sup_{K\in\cQ_0^d\cap\cK_0^d(g)}f(K).
  \end{displaymath}
\end{theorem}
\begin{proof}
  For $d\ge2$ and $K\in\cK_0^d(g)$, choose $C_m\to K$ and
  $\lambda_m>0$ as in \Cref{cor:smooth-dense}. Then
  $\lambda_m C_m\in\cQ_0^d\cap\cK_0^d(g)$ and
  $f(K)=\lim_m f(C_m)=\lim_m f(\lambda_m C_m)$. This proves both equalities.
  For $d=1$, every interval $K=[-a,b]\in\cK_0^1$ has a positive
  dilate in $\cQ_0^1$. Indeed, if $\lambda\max\{a,b\}<1$, then
  $(\lambda K)^\circ=\lambda K+L$, where $L$ is the interval with
  endpoints $\lambda a-(\lambda a)^{-1}$ and $(\lambda b)^{-1}-\lambda b$.
  Thus the same equalities hold.
\end{proof}

The same proof applies to any class closed under positive dilations
about the origin that admits $C^2_+$ approximation within the class.
We apply \Cref{thm:quadratic-transfer} to the volume product.

Let $V_d(K)$ denote $d$-dimensional volume. The Santal\'o point
$s(K)\in\inte K$ is the unique minimiser of $V_d((K-x)^\circ)$
over $x\in\inte K$. The centred volume product
\begin{equation}
  \mathcal P(K):=V_d(K)\,V_d((K-s(K))^\circ)
  \label{def:volumeproduct}
\end{equation}
is affine invariant, see \cite{Santalo1949,Schneider2014}. It is also
Hausdorff-continuous. Indeed, the minimum polar volume
$m(K):=V_d((K-s(K))^\circ)$ decreases under inclusion. If $K\subset M$,
then $m(M)\le V_d((M-s(K))^\circ)\le m(K)$. Since $m$ is homogeneous
of degree $-d$, for $t=d_T(K,M)$ we obtain
$\e^{-dt}m(K)\le m(M)\le\e^{dt}m(K)$. Continuity follows from
the equivalence of the two topologies and continuity of volume.

\begin{theorem}
  \label{thm:volume-product-reduction}
  The volume product satisfies
  \begin{displaymath}
    \inf_{K\in\cK_0^d}\mathcal P(K)
    = \inf_{K\in\cQ_0^d}\mathcal P(K)
    =\inf_{K\in\cQ_0^d} V_d(K)\,V_d(K+\Phi^{-1}(K)).
  \end{displaymath}
  The equalities also hold when the infima are restricted to
  origin-symmetric bodies.
\end{theorem}
\begin{proof}
  Put $f(K):=V_d(K)V_d(K^\circ)$. By the defining minimum,
  $\mathcal P(K)\le f(K)$, and $\mathcal P(K)=f(K-s(K))$.
  Since $K-s(K)\in\cK_0^d$, it follows that
  \begin{displaymath}
    \inf_{K\in\cK_0^d}\mathcal P(K)=\inf_{K\in\cK_0^d}f(K).
  \end{displaymath}\ignorespaces
  Both functionals are continuous and invariant under dilations
  about the origin. Apply \Cref{thm:quadratic-transfer} with $g=\Id$ to
  each of them, and use $K^\circ=K+\Phi^{-1}(K)$ for $K\in\cQ_0^d$.
  For origin-symmetric bodies, $s(K)=0$ and hence $\mathcal P(K)=f(K)$
  pointwise. Apply the same theorem with $g=-\Id$.
\end{proof}

Thus the Mahler lower-bound problem can be stated in terms of
$V_d(K)V_d(K+\Phi^{-1}(K))$ for $K\in\cQ_0^d$. See
\cite{Chen2026,IriyehShibata2020,Mahler1938,Reisner,SaintRaymond1981}.
When $s(K)=0$, the Blaschke--Santal\'o inequality
\cite{Santalo1949} bounds this product above by $V_d(\B^d)^2$.

Centring a quadratic irrational body at its Santal\'o point can take
it outside $\cQ_0^d$. Let $E$ be the centred planar ellipse with
semiaxes $a=1/2$, $b=1/8$ along the coordinate axes, and put
$K=E+(c,0)$, where $c=\sqrt{a^2-b^2}$. Since $c<a$, the origin
lies in $\inte K$. Squaring
$\sqrt{a^2y_1^2+b^2y_2^2}\le1-cy_1$ gives
\[
  K^\circ=\{y:b^2\|y\|^2+2cy_1\le1\},
\]
since the resulting inequality implies $cy_1\le1/2$.
This is a disk of radius $a/b^2=32$. Writing
$h(\theta)=h_E(\cos\theta,\sin\theta)$, we find that the radius
of curvature of $E$, and hence of $K$, is
$h''+h=a^2b^2/h^3$. Its maximum is $a^2/b=2$.
Moreover, $K\subset(a+c)\B^2\subset\inte\B^2$ gives
$h_{K^\circ}>h_K$ on $\Sph^1$. Thus $K\in\cQ_0^2$ by
\Cref{prop:smooth-summand}. By central symmetry, $s(K)=(c,0)$, so
$K-s(K)=E$. At the vertical normal the curvature radii of $E$ and
$E^\circ$ are $a^2/b=2$ and $b/a^2=1/2$, respectively.  The same
criterion gives $E\notin\cQ_0^2$.

\subsection{Iterations of the fixed-point map}
\label{sec:iter-fixed-point}

The iterates of $\Phi$ converge to a common ball at a universal geometric rate.

\begin{theorem}\label{thm:Phi-iterations}
  Put $q:=\sqrt{2}-1$ and define $\B^\star= \frac 1{\sqrt 2}\B^d$.
  Then $d_H(\Phi(L),\B^\star)\le q\,d_H(L,\B^\star)$ for every
  $L\in\cK_0^d$, and the constant $q$ is sharp.  Consequently,
  $\B^\star$ is the unique fixed point of $\Phi$, and
  \begin{equation}\label{eq:Phi-iterates}
    d_H(\Phi^n(L),\B^\star)\le q^n d_H(L,\B^\star).
  \end{equation}
  In particular, $\Phi^n(L)\to \B^\star$ in the Hausdorff metric for
  every $L\in\cK_0^d$.
\end{theorem}
\begin{proof}
  Put $K=\Phi(L)$ and $t=1/\sqrt2$. Write $a,b$ for the centred
  inradius and circumradius of $K$, and $r,R$ for those of $L$.
  If a unit vector $u$ satisfies $h_K(u)=a$, then $au\in K$ since
  $a\B^d\subset K$.
  If $h_K(u)=b$, then $bu\in K$ since the supporting hyperplane
  meets $b\B^d$ only at $bu$. Thus $\rho_K(u)=h_K(u)$ at both extrema.

  Since $h_{K^\circ}=1/\rho_K$ lies between $1/b$ and $1/a$
  on $\Sph^{d-1}$, the function $h_L=h_{K^\circ}-h_K$ attains
  its maximum $1/a-a$ at a minimum of $h_K$ and its minimum
  $1/b-b$ at a maximum of $h_K$. Hence
  \begin{equation}\label{eq:Phi-ball-comparison}
    a=\varphi(R),\qquad b=\varphi(r),
  \end{equation}
  where $\varphi$ is defined in \eqref{def:varphi-ball}.
  For $s>0$ put $x=\varphi(s)$. Then $x(x+s)=1$, so $0<x<1$.
  Subtracting $t^{-1}-t=t$ from $x^{-1}-x=s$ gives
  \[
    |x-t|=\frac{xt}{1+xt}|s-t|\le\frac{t}{1+t}|s-t|=q|s-t|.
  \]
  Applying this to $s=r,R$ yields
  \[
    d_H(\Phi(L),\B^\star)=\max\{|a-t|,|b-t|\}
    \le q\max\{|r-t|,|R-t|\}=q\,d_H(L,\B^\star).
  \]
  Since $\varphi(t)=t$, uniqueness and \eqref{eq:Phi-iterates} follow.
  For $L=s\B^d$ the ratio of the two distances tends to
  $(1-t)/t=q$ as $s\downarrow0$, proving sharpness.
\end{proof}

\section{Variable terms}
\label{sec:iter-vari-maps}

\subsection{Preliminaries}
\label{sec:preliminaries-1}

Let $L_j\in\cK_0^d$ for $j\ge1$. Write
\begin{displaymath}
  P_{j:n}:=P_{L_j}\circ\cdots\circ P_{L_n},\qquad 1 \leq j \le n,
  \qquad P_{j:j-1}:=\Id,
\end{displaymath}
where $P_L(K)=(K+L)^\circ$ as in \eqref{eq:PL-def}. We call
$K\in\cK_0^d$ the \emph{terminal body} of the finite continued
fraction $P_{1:n}(K)$, denoted by $[L_1,\ldots,L_n,K^\circ]$
in \cite{Molchanov2015}. Put
\begin{displaymath}
  \Delta_n:=\sup_{K,M\in\cK_0^d}
  d_T(P_{1:n}(K),P_{1:n}(M)),\qquad n\ge2.
\end{displaymath}
Recall that the \emph{standard approximants} are
\begin{displaymath}
  K_n:=P_{1:n}(\{0\}),\quad n\ge1.
\end{displaymath}
Since each $P_{L_j}$ reverses inclusion and $P_{1:n}(\R^d)=K_{n-1}$
for $n\ge2$, $P_{1:n}(K)$ lies between $K_n$ and $K_{n-1}$ for
every closed convex $K$ containing the origin. Both endpoints
are approached by taking $K=r\B^d$. Indeed, $P_{L_n}(r\B^d)$ tends
to $L_n^\circ$ as $r\downarrow0$ and to $\{0\}$ as $r\to\infty$
in the Hausdorff metric, and $P_{1:n-1}$ is Hausdorff-continuous
on compact convex sets containing the origin. Thus, by
\Cref{prop:order-interval},
\begin{displaymath}
  \Delta_n=d_T(K_n,K_{n-1}).
\end{displaymath}
The order intervals with endpoints $K_{n-1},K_n$ are nested, since
$K_{n+1}=P_{1:n}(L_{n+1}^\circ)$ lies between these endpoints.
Starting with $K_2\subset K_1$, we obtain
\begin{displaymath}
  K_{2m}\uparrow K^- = \overline{\bigcup_{m\ge1} K_{2m}},
  \quad K_{2m+1}\downarrow K^+= \bigcap_{m\ge0}K_{2m+1},
  \quad K_2\subset K^-\subset K^+\subset K_1,
\end{displaymath}
and compactness of the order interval $[K_2,K_1]$ gives
\begin{displaymath}
  \Delta_n=d_T(K_n,K_{n-1})\downarrow d_T(K^-,K^+).
\end{displaymath}

\begin{proposition}
  \label{thm:extremal-criterion}
  The standard approximants converge if and only if $\Delta_n\to0$,
  or equivalently, $K^-=K^+$. In this case the common limit
  $K_\infty$ satisfies, for $n\ge2$ and every compact convex set
  $K$ containing the origin,
  \begin{align}
    d_T(P_{1:n}(K),K_\infty)
    &\le\Delta_n,
      \label{eq:terminal-error-Delta}\\
    d_H(P_{1:n}(K),K_\infty)
    &\le\|K_1\|(\e^{\Delta_n}-1).
      \label{eq:terminal-error-Hausdorff}
  \end{align}
\end{proposition}
\begin{proof}
  The two parity limits coincide exactly when their Thompson distance
  is zero. In this case $P_{1:n}(K)$ and $K_\infty$ both lie between
  $K_n$ and $K_{n-1}$. Apply \Cref{prop:order-interval} and
  \eqref{eq:H-by-T}, using $R=\|K_1\|$.
\end{proof}

Write $A_j\subset B_j$ for the lower and upper limits of the
standard approximants of the tail starting at $L_j$, so
$A_1=K^-$ and $B_1=K^+$. Passing to the two parity limits gives
\begin{equation}
  A_j=P_{L_j}(B_{j+1}),\qquad B_j=P_{L_j}(A_{j+1}).
  \label{eq:extremal-tail-identities}
\end{equation}

We now allow the coefficients $L_j$ to be arbitrary compact convex
sets containing the origin, possibly on their boundaries. The
approximants and their tail limits may now be unbounded. The same
inclusion argument still gives monotonicity of the even and odd
subsequences of every tail.

Write $d(x,C)=\inf_{y\in C}\|x-y\|$ for a nonempty closed set
$C$. We say that $C_n\to C$ \emph{locally} (in the local Hausdorff
topology) if, for every $R>0$,
\begin{displaymath}
  \sup_{\|x\|\le R}|d(x,C_n)-d(x,C)|\to 0.
\end{displaymath}
For increasing nonempty closed sets the distance functions decrease
pointwise to the distance to the closure of the union. For decreasing
closed sets containing $0$ they increase pointwise to the distance to
the intersection. Indeed, nearest points $y_n\in C_n$ to a fixed $x$
satisfy $\|x-y_n\|\le\|x\|$, and every cluster point belongs to the
intersection. In both cases Dini's theorem gives uniform convergence
on compact balls, since the limiting distance function is continuous.

\begin{lemma}\label{lem:finite-tail-shift}
  For each $j\ge1$, local convergence of $(K_n)$ is equivalent to
  local convergence of $(P_{j:n}(\{0\}))_{n\ge j}$, and hence to
  $A_j=B_j$.
\end{lemma}
\begin{proof}
  Write $C_{j,n}:=P_{j:n}(\{0\})$. The even- and odd-length
  approximants of each tail have respective local limits
  \[
    A_j=\overline{\bigcup_{m\ge1}C_{j,j+2m-1}},\qquad
    B_j=\bigcap_{m\ge0}C_{j,j+2m},\qquad A_j\subset B_j.
  \]
  Thus the tail converges locally exactly when $A_j=B_j$.
  Addition of $L_j$ preserves local convergence since $L_j$ is compact
  and $d(x,L_j+C)=\min_{y\in L_j}d(x-y,C)$. Polarity takes the closure
  of an increasing union to the intersection of the polars and vice
  versa by the bipolar theorem. Thus \eqref{eq:extremal-tail-identities}
  still holds. Since both sums are closed, $A_j=B_j$ is equivalent to
  $L_j+B_{j+1}=L_j+A_{j+1}$, hence to $A_{j+1}=B_{j+1}$ by cancellation
  of the finite support function $h_{L_j}$. Iteration proves the claim.
\end{proof}

For $L_j\in\cK_0^d$, the equations $M_j=P_{L_j}(M_{j+1})$, $j\ge1$,
have a unique solution in $\cK_0^d$ exactly when the standard
approximants converge. Indeed, $M_j=P_{j:n}(M_{n+1})$ forces
$A_j\subset M_j\subset B_j$, and by \Cref{lem:finite-tail-shift}
the bounds coincide at every level in the convergent case. By
\eqref{eq:extremal-tail-identities}, both $(A_1,B_2,A_3,\ldots)$
and $(B_1,A_2,B_3,\ldots)$ are solutions.

\subsection{A series criterion for arbitrary coefficients}
\label{subsec:vector-series-criterion}

The increment condition below links levels $j$ and $j+2$. If
$x_j-x_{j+2}\in L_{j+1}$ and $x_{j+2}\in C$, then $x_j\in L_{j+1}+C$.
Thus $h_{(L_{j+1}+C)^\circ}(x_j)\le1$. Adding $L_j$ to the polar
increases this support value by $h_{L_j}(x_j)$.

The threshold $1$ also comes from polarity. If the fraction converges,
then $B_j\subset B_{j+1}^\circ$, so vectors in consecutive tail limits
have scalar product at most $1$. We show that if the increments
satisfy the stated condition and the support sum is finite, then
$x_j/t_j\in B_j$ for some $t_j\to1$.

\begin{theorem}\label{thm:vector-series-criterion}
  Let $L_1,L_2,\ldots$ be compact convex subsets of $\R^d$ containing
  the origin. The standard approximants $K_n=P_{1:n}(\{0\})$ converge
  in the local Hausdorff topology if and only if every sequence
  $(x_j)_{j\ge1}$ in $\R^d$ with
  \begin{equation}\label{eq:vector-series-path}
    x_j-x_{j+2}\in L_{j+1}\quad(j\ge1),\qquad
    \liminf_{j\to\infty}\langle x_j,x_{j+1}\rangle>1
  \end{equation}
  satisfies
  \begin{equation}\label{eq:vector-series-test}
    \sum_{j=1}^{\infty}h_{L_j}(x_j)=\infty.
  \end{equation}
  When the approximants converge, their limit $K=K^-=K^+$ has the
  following properties.
  \begin{enumerate}
  \item $K$ is compact if and only if
    $0\in\inte(L_1+L_3+\cdots+L_{2m+1})$ for some $m\ge0$.
    For every such $m$, $K_n$ is compact for $n\ge2m+1$, and $d_H(K_n,K)\to0$ as
    $n\to\infty$.
  \item $0\in\inte K$ if and only if
    $0\in\inte(L_2+L_4+\cdots+L_{2m})$ for some $m\ge1$.
  \end{enumerate}
  Even without convergence, the two finite-sum interior conditions
  together imply that there exist $0<a\le b<\infty$ such that
  $a\B^d\subset K_n\subset b\B^d$ for all sufficiently large $n$.
  If the approximants also converge locally, then $K\in\cK_0^d$
  and $K_n\to K$ in the Thompson metric.
\end{theorem}
\begin{proof}
  Write $h_j=h_{L_j}$ and $C_{j,n}=P_{j:n}(\{0\})$. For a closed
  convex set $C$ containing $0$, let
  $p_C(x):=\inf\{t>0:x\in tC\}$, with $\inf\varnothing=\infty$.
  For $t>0$, closedness gives $\{p_C\le t\}=tC$. By the bipolar
  theorem this is also $\{h_{C^\circ}\le t\}$. Hence
  $p_C=h_{C^\circ}$, and additivity of support functions gives
  \begin{equation}\label{eq:vector-series-two-step}
    p_{P_{j:j+1}(C)}(x)=h_j(x)+p_{L_{j+1}+C}(x).
  \end{equation}
  For compact convex $L$ containing $0$ we also have
  \[
    \{p_{L+C}\le t\}=tL+\{p_C\le t\},\qquad t\ge0.
  \]
  For $t>0$ both sides equal $t(L+C)$ since $L+C$ is closed.  At
  $t=0$, the set $\{p_C=0\}$ consists of all $u$ with $su\in C$ for
  every $s\ge0$, that is, it is the recession cone
  $\operatorname{rec} C$.
  If $ku\in L+C$ for every positive integer
  $k$, write $ku=\ell_k+c_k$ with $\ell_k\in L$, $c_k\in C$. Then
  $c_k/k\to u$ and $sc_k/k\in C$ for $k\ge s\ge0$.  Closedness gives
  $su\in C$, proving $\operatorname{rec}(L+C)=\operatorname{rec} C$
  since $0\in L$, see
  \cite[Corollaries~8.3.2 and~9.1.2]{Rockafellar1970}.

  \emph{Necessity.} Suppose $A_1=B_1$. Let $(x_j)$ satisfy the
  increment condition in \eqref{eq:vector-series-path} and
  $\sum_j h_j(x_j)<\infty$. Put
  \[
    t_j=1+\sum_{k\ge0}h_{j+2k}(x_{j+2k}).
  \]
  Then $t_j=h_j(x_j)+t_{j+2}$ and $t_j\to1$.
  Fix $j\ge1$ and $m\ge0$, and put $n=j+2m$. We show by backward
  induction that $x_i\in t_iC_{i,n}$ for $i=n,n-2,\ldots,j$.
  At $i=n$ this follows from $p_{C_{n,n}}(x_n)=h_n(x_n)\le t_n$.
  If $x_{i+2}\in t_{i+2}C_{i+2,n}$, then $t_{i+2}\ge1$ gives
  \[
    x_i=(x_i-x_{i+2})+x_{i+2}
    \in t_{i+2}(L_{i+1}+C_{i+2,n}).
  \]
  Thus \eqref{eq:vector-series-two-step} yields
  $p_{C_{i,n}}(x_i)\le h_i(x_i)+t_{i+2}=t_i$.

  Intersecting over $m\ge0$ gives $x_j/t_j\in B_j$.
  By \Cref{lem:finite-tail-shift}, all tails converge, so
  $B_j=(L_j+B_{j+1})^\circ\subset B_{j+1}^\circ$. Consequently,
  $\langle x_j,x_{j+1}\rangle\le t_jt_{j+1}\to1$, ruling out
  \eqref{eq:vector-series-path}.

  \emph{Sufficiency.} Suppose $A_1\ne B_1$. Choose
  $z_1\in B_1\setminus A_1$. Since $A_1=(L_1+B_2)^\circ$, there
  exists $z_2\in B_2$ such that
  \[
    \eta:=h_1(z_1)+\langle z_1,z_2\rangle-1>0.
  \]
  Set $s_1=s_2=1$, so $p_{B_i}(z_i)\le s_i$ for $i=1,2$. Given
  $p_{B_j}(z_j)\le s_j$, put $s_{j+2}=s_j-h_j(z_j)$.
  Since $B_j=P_{j:j+1}(B_{j+2})$,
  \eqref{eq:vector-series-two-step} yields
  \[
    0\le p_{L_{j+1}+B_{j+2}}(z_j)
    =p_{B_j}(z_j)-h_j(z_j)\le s_{j+2}.
  \]
  The sublevel-set identity above gives
  \[
    z_j\in s_{j+2}L_{j+1}
       +\{y:p_{B_{j+2}}(y)\le s_{j+2}\}.
  \]
  Thus, even if $s_{j+2}=0$, we can choose $z_{j+2}$ with
  \begin{equation}\label{eq:vector-series-decomposition}
    z_j-z_{j+2}\in s_{j+2}L_{j+1},\qquad
    p_{B_{j+2}}(z_{j+2})\le s_{j+2}.
  \end{equation}
  In the case $s_{j+2}=0$ this amounts to taking $z_{j+2}=z_j$
  in $\operatorname{rec}B_{j+2}$. Since
  $s_j-s_{j+2}=h_j(z_j)\ge0$, each parity subsequence of $(s_j)$
  is nonincreasing and telescoping gives $\sum_j h_j(z_j)\le2$.

  Put $q_j=\langle z_j,z_{j+1}\rangle-s_{j+1}s_{j+2}$.
  Then $q_1=\eta$ and \eqref{eq:vector-series-decomposition} gives
  \[
    q_{j+1}-q_j
    =s_{j+2}h_{j+1}(z_{j+1})
      -\langle z_j-z_{j+2},z_{j+1}\rangle\ge0.
  \]
  Let $a,b$ be the limits of the odd and even subsequences of $(s_j)$.
  Since $q_j\ge\eta$, we obtain
  \[
    \liminf_{j\to\infty}\langle z_j,z_{j+1}\rangle\ge ab+\eta.
  \]
  Choose $a'>a$ and $b'>b$ with $a'b'<ab+\eta$, and put $d_j=a'$
  for odd $j$ and $d_j=b'$ for even $j$.

  Choose $N$ so that $s_j\le d_j$ for $j\ge N$ and set $x_j=z_j/d_j$
  on this tail. Since $d_{j+2}=d_j$, \eqref{eq:vector-series-decomposition}
  gives $x_j-x_{j+2}\in L_{j+1}$ for $j\ge N$. Moreover,
  \[
    \liminf_j\langle x_j,x_{j+1}\rangle
    \ge\frac{ab+\eta}{a'b'}>1,\qquad
    \sum_{j\ge N}h_j(x_j)
    \le\frac{2}{\min\{a',b'\}}<\infty.
  \]
  Extending backwards by $x_j=x_{j+2}$ preserves both the increment
  condition and the finiteness of the series. Thus
  \eqref{eq:vector-series-path} holds but \eqref{eq:vector-series-test}
  fails, proving sufficiency.

  \emph{Compactness and interior.}  Put $N_j=\{u:h_j(u)=0\}$. Taking
  zero sets in \eqref{eq:vector-series-two-step} gives
  $\operatorname{rec}P_{j:j+1}(C)=N_j\cap\operatorname{rec}C$.  Since
  $\operatorname{rec}(L_j^\circ)=N_j$, iteration and then intersection
  of the odd-length truncations give
  \[
    \operatorname{rec}C_{j,j+2m}=\bigcap_{k=0}^{m}N_{j+2k},
    \qquad
    \operatorname{rec}B_j=\bigcap_{k\ge0}N_{j+2k}.
  \]
  By \cite[Theorem~8.4]{Rockafellar1970}, $B_j$ is bounded exactly
  when the infinite intersection is $\{0\}$. By compactness of the
  unit sphere, this holds if and only if some finite intersection
  is $\{0\}$. Since the $h_i$ are nonnegative, this means that the
  support function of $L_j+L_{j+2}+\cdots+L_{j+2m}$ is positive on
  the sphere, or equivalently that the sum contains $0$ in its
  interior. In that case $C_{j,j+2m}$ is already bounded.

  For $j=1$, convergence gives $K=B_1$, yielding the odd-sum criterion
  for compactness. A bounded odd approximant contains all later
  approximants, so local convergence is then Hausdorff convergence. At
  $j=2$, the even-sum condition is equivalent to boundedness of $B_2$,
  hence to $0\in\inte A_1$ because $A_1=(L_1+B_2)^\circ$. Under this
  condition some $C_{2,2m}$ is bounded, so
  $K_{2m}=(L_1+C_{2,2m})^\circ$ contains a ball about $0$, as do all
  later approximants. Together the two conditions place all
  sufficiently late approximants between fixed balls $a\B^d$ and
  $b\B^d$, $0<a\le b<\infty$. On this interval the Hausdorff and
  Thompson topologies agree.
\end{proof}

\begin{example}
  On the line, take $L_{2k-1}=[0,1]$ and $L_{2k}=[-1,0]$. Iterating
  $P_L(C)=(L+C)^\circ$ gives
  \begin{displaymath}
    K_{2m}=[-m,0]\quad(m\ge1),\qquad
    K_{2m+1}=(-\infty,1/(m+1)]\quad(m\ge0).
  \end{displaymath}
  The two subsequences converge locally to the same half-line
  $(-\infty,0]$, although the extended Hausdorff distance between
  consecutive approximants is infinite.
\end{example}

\begin{corollary}\label{cor:vector-series-two-directions}
  Suppose that $\langle v,w\rangle>0$ and
  \begin{displaymath}
    \sum_{k\ge1}h_{L_{2k-1}}(v)<\infty,\qquad
    \sum_{k\ge1}h_{L_{2k}}(w)<\infty .
  \end{displaymath}
  Then the standard approximants diverge. In particular, convergence
  requires $\sum_jh_{L_j}(u)=\infty$ for every unit vector $u$,
  equivalently, exhaustion of $\R^d$ by the Minkowski partial sums.
\end{corollary}
\begin{proof}
  Take $x_{2k-1}=cv$ and $x_{2k}=cw$, with $c>0$ large enough that
  $c^2\langle v,w\rangle>1$. All increments vanish, so
  \Cref{thm:vector-series-criterion} gives divergence. For the second
  assertion take $v=w=u$. The support functions of the partial sums
  are continuous and increase with $n$, so compactness of the sphere
  upgrades pointwise divergence to uniform divergence. Thus the
  partial sums eventually contain every fixed ball about the origin.
\end{proof}

\begin{corollary}\label{thm:summable-circumradii}
  If $\sum_j\|L_j\|<\infty$, the standard approximants diverge.
\end{corollary}
\begin{proof}
  Apply \Cref{cor:vector-series-two-directions} with $v=w$ a unit
  vector, using $h_{L_j}(v)\le\|L_j\|$.
\end{proof}

For positive scalar coefficients, the Seidel--Stern criterion is
invariant under a common dilation. For polar--Minkowski continued
fractions, a common dilation can change convergence.

\begin{corollary}
  \label{cor:common-dilation}
  Let $L_1,L_2,\ldots$ be compact convex subsets of $\R^d$ containing
  the origin. For $t>0$, let
  $K_n^{(t)}:=P_{tL_1}\circ\cdots\circ P_{tL_n}(\{0\})$. Put
  \[
    \Gamma:=\sup\bigg\{
      \liminf_{j\to\infty}\langle x_j,x_{j+1}\rangle
      : x_j-x_{j+2}\in L_{j+1}\ (j\ge1),\
      \sum_{j\ge1}h_{L_j}(x_j)<\infty
    \bigg\}.
  \]
  Then $\Gamma\in[0,\infty]$, and the approximants $K_n^{(t)}$ converge
  locally if and only if $\Gamma\le t^{-2}$. In particular, if
  $0<\Gamma<\infty$, the set of scales at which convergence holds
  is $(0,\Gamma^{-1/2}]$.
\end{corollary}
\begin{proof}
  The zero sequence gives $\Gamma\ge0$. Writing $y_j=tx_j$ gives
  $y_j-y_{j+2}\in tL_{j+1}$ exactly when $x_j-x_{j+2}\in L_{j+1}$.
  Both $h_{tL_j}(y_j)$ and $\langle y_j,y_{j+1}\rangle$ are $t^2$
  times the corresponding quantities for $L_j$ and $x_j$.
  Thus \Cref{thm:vector-series-criterion} gives divergence exactly
  when $\Gamma>t^{-2}$.
\end{proof}

\begin{example}\label{ex:convergent-scales-endpoint}
  The value $\Gamma=1$ in \Cref{cor:common-dilation} occurs even
  for origin-symmetric planar bodies containing the origin in their
  interiors. Put $u_j=\sqrt2(\cos(j\pi/3),\sin(j\pi/3))$ for $j\ge0$
  and $v_j=u_{j-1}-u_{j+1}$, $L_j=[-v_j,v_j]+2^{-j}\B^2$, $j\ge1$.
  Then $v_j\perp u_j$, $\|v_j\|=\sqrt6$, and
  $\langle u_j,u_{j+1}\rangle=1$. Taking $x_j=u_j$ gives $\Gamma\ge1$, since
  $u_j-u_{j+2}=v_{j+1}\in L_{j+1}$ and $h_{L_j}(u_j)=\sqrt2\,2^{-j}$.

  To prove the reverse bound, take any sequence $(x_j)$ in the
  definition of $\Gamma$. Since
  \begin{displaymath}
    h_{L_j}(x_j)=|\langle x_j,v_j\rangle|+2^{-j}\|x_j\|\to 0,
  \end{displaymath}
  we have $x_j=a_j u_j+o(1)$ with $a_j=\langle x_j,u_j\rangle/2$.
  The inclusion $x_j-x_{j+2}\in L_{j+1}$ gives
  \begin{displaymath}
    |\langle x_j-x_{j+2},u_{j+1}\rangle|\le\sqrt2\,2^{-(j+1)},
    \qquad \|x_j-x_{j+2}\|\le\sqrt6+2^{-(j+1)}.
  \end{displaymath}
  The first bound gives $a_j-a_{j+2}\to0$, since both $u_j$ and
  $u_{j+2}$ have scalar product $1$ with $u_{j+1}$. Hence
  $x_j-x_{j+2}=a_jv_{j+1}+o(1)$, and the second bound gives
  $\limsup_j|a_j|\le1$. It follows that
  $\langle x_j,x_{j+1}\rangle=a_ja_{j+1}+o(1)\le1+o(1)$.
  Thus $\Gamma=1$, and the approximants $K_n^{(t)}$ converge
  exactly for $0<t\le1$.
\end{example}

\subsection{Convergence rates}
\label{sec:convergence-rates}

Throughout this subsection, assume that $L_j\in\cK_0^d$ for every
$j$. In particular, $L_{j+1}^\circ$ is bounded and $L_j$ contains
a ball about the origin, so the constants
\begin{equation}
  \label{eq:cj-def}
  c_j
  :=\max\{c>0:cL_{j+1}^\circ\subset L_j\},\qquad j\ge1,
\end{equation}
are well defined and strictly positive.
Write $D_n=\e^{\Delta_n}-1$, where $\Delta_n=d_T(K_n,K_{n-1})$.

\begin{theorem}\label{thm:variable-bound}
  For $n\ge2$, let $\alpha_1=0$, $\alpha_n=1$ and
  $0\le\alpha_j\le1$ for $1<j<n$. Put
  $\gamma_j=(1-\alpha_j)\alpha_{j+1}c_j$ for $1\le j<n$. Then
  \begin{equation}\label{eq:split-gap}
    D_n\le\frac{1}{\sinh^2\!\left(\sum_{j=1}^{n-1}
        \operatorname{arsinh}\sqrt{\gamma_j}\right)}.
  \end{equation}
\end{theorem}
\begin{proof}
  Let $S(K)=K^\circ$ and $T_L(K)=L+K$. Splitting each $L_j$ as
  $\alpha_jL_j+(1-\alpha_j)L_j$ gives
  \[
    P_{1:n}=S\circ Q_1\circ\cdots\circ Q_{n-1},\qquad
    Q_j=T_{(1-\alpha_j)L_j}\circ S\circ T_{\alpha_{j+1}L_{j+1}}.
  \]
  Thus each interior coefficient $L_j$ contributes $\alpha_jL_j$
  to the pair on its left and $(1-\alpha_j)L_j$ to the pair on its
  right. First assume $0<\alpha_j<1$ for $1<j<n$.
  For $G_1=(1-\alpha_j)L_j$ and
  $G_2=\alpha_{j+1}L_{j+1}$ we have $\gamma_jG_2^\circ\subset G_1$ and
  $S\circ Q_j=P_{G_1}\circ P_{G_2}$.  Since $S$ is a Thompson
  isometry, \Cref{lem:two-steps} gives
  \[
    \tanh\!\left(\tfrac 14 d_T(Q_j(K),Q_j(M))\right)
    \le\beta(4\gamma_j)\tanh\!\left(\tfrac 14 d_T(K,M)\right).
  \]
  Since $\tanh(d_T(K,M)/4)\le1$, iteration and passage to the
  supremum over $K,M\in\cK_0^d$ give, by \eqref{eq:beta-c-def},
  \begin{equation}\label{eq:beta-bound}
    \tanh(\Delta_n/4)\le\prod_{j=1}^{n-1}\beta(4\gamma_j)
    =\e^{-2p},\qquad
    p:=\sum_{j=1}^{n-1}\operatorname{arsinh}\sqrt{\gamma_j}.
  \end{equation}
  By continuity this holds for all admissible weights. If
  $\alpha_{j+1}$ is the first positive weight, then $\alpha_j=0$,
  so $\gamma_j>0$ and hence $p>0$. With
  $q=\tanh(\Delta_n/4)$ we obtain
  \[
    D_n=\frac{4q}{(1-q)^2}
    \le\frac{4\e^{-2p}}{(1-\e^{-2p})^2}
    =\frac1{\sinh^2 p}. \qedhere
  \]
\end{proof}

\begin{corollary}
  \label{cor:variable-bound}
  For $n\ge2$, put $S_{n-1}:=\sum_{j=1}^{n-1}\sqrt{c_j}$ and
  $\theta_n:=\pi/(n+1)$. Then
  \begin{equation}
    \e^{\Delta_n}-1
      \le\frac{4\cos^2\theta_n}{S_{n-1}^2}.
      \label{eq:partial-sum-gap}
  \end{equation}
  For each $n\ge2$, the factor $4\cos^2\theta_n$ is sharp even
  for centred balls.
  With $\beta(c)$ as in \eqref{eq:beta-c-def}, we also have
  \begin{equation}
    \e^{\Delta_n}-1
    \le \min\bigg\{\frac{2}{c_1}\prod_{j=2}^{n-1}\beta(c_j),
    \frac{2}{c_{n-1}}\prod_{j=1}^{n-2}\beta(c_j)\bigg\},
    \qquad n\ge2,
    \label{eq:beta-product-gap}
  \end{equation}
  where both products equal $1$ for $n=2$. If
  \begin{equation}
    \sum_{j=1}^{\infty}\sqrt{c_j}=\infty,
    \label{eq:adjacent-series-condition}
  \end{equation}
  then the standard approximants converge to $K_\infty\in\cK_0^d$ and
  the compositions $P_{1:n}(K)$ converge to the same limit uniformly
  over all compact convex terminal sets $K$ containing the origin.
\end{corollary}
\begin{proof}
  For \eqref{eq:partial-sum-gap}, put $w_j:=\sin(j\theta_n)$ for
  $0\le j\le n+1$ and choose
  \begin{displaymath}
    \alpha_j=\frac{w_{j-1}}{2w_j\cos\theta_n},\qquad 1\le j\le n.
  \end{displaymath}
  Since $w_{j-1}+w_{j+1}=2w_j\cos\theta_n$, we have
  $1-\alpha_j=w_{j+1}/(2w_j\cos\theta_n)$. Thus the weights are
  admissible and $(1-\alpha_j)\alpha_{j+1}=(2\cos\theta_n)^{-2}$
  for $1\le j<n$. By superadditivity
  of $\sinh$ on $[0,\infty)$, \eqref{eq:split-gap} gives
  \[
    D_n\le\left(\sum_{j=1}^{n-1}\sqrt{\gamma_j}\right)^{-2}
        =\frac{4\cos^2\theta_n}{S_{n-1}^2}.
  \]
  If $S_{n-1}\to\infty$, then
  $\Delta_n\to0$, and \Cref{thm:extremal-criterion} gives all the
  convergence assertions.

  For \eqref{eq:beta-product-gap}, take $\alpha_j=1/2$ for $1<j<n$.
  Then $\gamma_j\ge c_j/4$ for all $j$ and $\gamma_k\ge c_k/2$
  for $k\in\{1,n-1\}$. Put $y_j=\operatorname{arsinh}\sqrt{\gamma_j}$.
  Since $\sinh(x+y)\ge\e^x\sinh y$ for $x,y\ge0$, we may separate
  either endpoint $k$ in \eqref{eq:split-gap}. Using
  $\e^{-2y_j}=\beta(4\gamma_j)\le\beta(c_j)$, we obtain
  \[
    D_n\le\frac{1}{\gamma_k}\prod_{1\le j<n,j\ne k}\e^{-2y_j}
    \le\frac{2}{c_k}\prod_{1\le j<n,j\ne k}\beta(c_j).
  \]

  To prove sharpness of \eqref{eq:partial-sum-gap}, take
  $L_j=tw_j^2\B^d$ for $1\le j\le n$ and let $t\downarrow0$ with
  $n$ fixed. Write $U$ and $V$ for the sums of $w_j^2$ over the
  odd and even indices in $\{1,\ldots,n\}$, respectively. For
  $x=O(t)$ the two-step map on radii with coefficients $ta,tb$ gives
  \[
    \frac{tb+x}{1+ta(tb+x)}=tb+x+O(t^3).
  \]
  Starting at zero and iterating in pairs, we see that the even
  approximant among $K_{n-1},K_n$ has radius $tV+O(t^3)$. For the
  odd approximant, applying the same argument to the tail starting
  at index $2$ and then taking the outer step gives radius
  $(tU+O(t^3))^{-1}$. Hence $D_n\sim(t^2UV)^{-1}$. Multiplying the
  recurrence for $w_j$ by $w_j$ and summing separately over the odd
  and even indices gives
  \begin{displaymath}
    S_{n-1}/t=\sum_{j<n}w_jw_{j+1}
    =2\cos\theta_n\,U=2\cos\theta_n\,V.
  \end{displaymath}
  Thus $D_n S_{n-1}^2\to4\cos^2\theta_n$, proving sharpness.
\end{proof}

\begin{corollary}\label{cor:universal-adjacent}
  Let $(c_j)_{j\ge1}$ be a prescribed sequence of positive
  numbers. The following statements are equivalent.
  \begin{enumerate}
  \item $\sum_{j\ge1}\sqrt{c_j}=\infty$.
  \item For every sequence $(L_j)_{j\ge1}$ in $\cK_0^d$ satisfying
    $\max\{c>0:cL_{j+1}^\circ\subset L_j\}=c_j$, $j\ge1$, the standard
    approximants converge.
  \end{enumerate}
\end{corollary}
\begin{proof}
  Sufficiency is \Cref{cor:variable-bound}. Conversely, if the series
  is finite, put $c_0=0$ and
  $b_j=\max\{\sqrt{c_{j-1}},\sqrt{c_j}\}$. Choose $a_1>0$ and
  $a_{j+1}=c_j/a_j$. For $d\ge2$ take centred ellipsoids with semiaxes
  $(b_j,a_j,\ldots,a_j)$ in fixed coordinates. Their adjacent
  constants are $\min\{b_jb_{j+1},a_ja_{j+1}\}=c_j$, by comparing the
  axes with the reciprocal axes of the polar. Since $\sum b_j<\infty$,
  \Cref{cor:vector-series-two-directions} with $v=w=e_1$ gives
  divergence. On the line the intervals $[-a_j,b_j]$ give the same
  conclusion.
\end{proof}

Whenever convergence holds, each of the gap bounds in
\Cref{cor:variable-bound} gives uniform Thompson and Hausdorff error
estimates by \eqref{eq:terminal-error-Delta} and
\eqref{eq:terminal-error-Hausdorff}.

\begin{corollary}
  \label{cor:uniform-c-inradius}
  If there is a constant $c>0$ such that
  $cL_{j+1}^\circ\subset L_j$ for every $j$, then $P_{1:n}(K)$
  converges to a common limit uniformly over all compact convex
  terminal sets $K$ containing the origin, and
  \begin{displaymath}
    \e^{\Delta_n}-1\le 2c^{-1}\beta(c)^{n-2},\qquad n\ge2.
  \end{displaymath}\ignorespaces
  In particular, if $r\B^d\subset L_j$ for some fixed $r>0$ and
  every $j$, this bound holds with $c=r^2$.
\end{corollary}

\begin{proof}
  Since $c_j\ge c$ and $\beta$ is decreasing, the assertions follow
  from \Cref{cor:variable-bound}. If $r\B^d\subset L_j$ for all $j$,
  then $r^2 L_{j+1}^\circ\subset r\B^d\subset L_j$.
\end{proof}

For $L_j=L$, put $c=c_L$ and $\beta=\beta(c)$. The preceding
corollary bounds the gap $D_n$ by $2c^{-1}\beta^{n-2}$. By
\eqref{eq:terminal-error-Delta} this also bounds $D(K_n,K_L)$.
For the latter quantity, \Cref{thm:fixed-convergence} gives the
smaller bound
\[
  \frac{\beta^{n-1}}{1-\beta}
  =\frac{1-\beta}{c}\,\beta^{n-2},
\]
since $c=(1-\beta)^2/\beta$. Both bounds have the same sharp
exponential base.

\begin{example}[Harmonic coefficients]
  Suppose that $j^{-1}\B^d\subset L_j$ for every $j\ge1$. Using
  $L_{j+1}^\circ\subset(j+1)\B^d$ and \eqref{eq:beta-c-def}, we get
  \[
    c_j\ge a_j:=\frac1{j(j+1)},\qquad
    \beta(a_j)=\frac{j}{j+1}.
  \]
  With $\alpha_1=0$, $\alpha_n=1$ and $\alpha_j=1/2$ for $1<j<n$,
  we have $4\gamma_1\ge2c_1\ge1$ and $4\gamma_j\ge c_j\ge a_j$ for
  $2\le j<n$. Since $\beta$ is decreasing, \eqref{eq:beta-bound} gives
  \begin{equation}\label{eq:harmonic-gap-rate}
    \tanh(\Delta_n/4)
    \le \beta(2c_1)\prod_{j=2}^{n-1}\beta(c_j)
    \le \beta(1)\prod_{j=2}^{n-1}\frac{j}{j+1}
    =\frac{3-\sqrt5}{n}.
  \end{equation}
  The first bound in \eqref{eq:beta-product-gap} gives the simpler
  estimate $\e^{\Delta_n}-1\le8/n$.

  The balls $L_j=j^{-1}\B^d$ attain the order $n^{-1}$.  In this case
  $K_n=u_n\B^d$, where $u_n=[1,1/2,\ldots,1/n]$ is the radius of the
  $n$th approximant and $u_n\to u_\infty>0$.
  As in Appendix~\ref{app:homothetic}, the continuant denominators
  $b_n$ satisfy $b_0=b_1=1$ and, for $n\ge2$,
  \[
    b_n=b_{n-2}+\frac{b_{n-1}}n,\qquad
    |u_n-u_{n-1}|=\frac1{b_nb_{n-1}}.
  \]
  By induction and Stirling's formula,
  \[
    b_{2k}=b_{2k+1}
    =\prod_{i=1}^{k}\frac{2i+1}{2i}
    =\frac{2k+1}{4^k}\binom{2k}{k}
    \sim 2\sqrt{k/\pi}.
  \]
  Hence $b_nb_{n-1}\sim 2n/\pi$, and the mean value theorem gives
  \[
    \Delta_n=|\log u_n-\log u_{n-1}|
    \sim \frac{|u_n-u_{n-1}|}{u_\infty}
    \sim \frac{\pi}{2u_\infty n}.
  \]
\end{example}

\subsection{Periodic sequences}
\label{sec:periodic-sequences}

Extend $L_1,\ldots,L_p\in\cK_0^d$ periodically and put
$c_*:=\min\{c_1,\ldots,c_p\}>0$. Here $c_p$ compares $L_p$ with
$L_1^\circ$.

\begin{corollary}
  \label{cor:periodic-cycle-convergence}
  There is a unique $p$-tuple $(M_1,\ldots,M_p)\in(\cK_0^d)^p$
  satisfying $M_j=P_{L_j}(M_{j+1})$, with $M_{p+1}=M_1$.
  Extend $M_j$ periodically. For each fixed $j$, the tails
  $P_{j:n}(K)$ converge to $M_j$ uniformly over all compact convex
  terminal sets $K$ containing the origin. Moreover,
  $\Delta_n=O(\gamma^n)$, where
  \begin{displaymath}
    \gamma:=\left(\prod_{j=1}^p\beta(c_j)\right)^{1/p}
    \le\beta(c_*)<1
  \end{displaymath}
  and $\beta$ is defined in \eqref{eq:beta-c-def}. The base
  $\beta(c_*)$ is sharp among bounds depending only on $c_*$.
\end{corollary}
\begin{proof}
  Apply \Cref{cor:variable-bound} to each cyclic shift. The limits
  $M_j$ are periodic and satisfy the cycle equations by continuity.
  Any other $p$-periodic solution $(S_j)$ satisfies
  $S_j=P_{j:n}(S_{n+1})\to M_j$ by uniform convergence.

  In \eqref{eq:beta-product-gap}, each full period contributes
  $\gamma^p$ and $c_{n-1}\ge c_*$, giving $\Delta_n=O(\gamma^n)$.
  For the constant sequence $L_j=\sqrt{c_*}\B^d$, which is
  $p$-periodic for every $p$, the ball calculation in the proof of
  \Cref{thm:fixed-convergence} gives
  \[
    \lim_{n\to\infty}d_T(K_n,K_\infty)^{1/n}=\beta(c_*).
  \]
  Since $d_T(K_n,K_\infty)\le\Delta_n$ by
  \eqref{eq:terminal-error-Delta}, the base $\beta(c_*)$ is sharp.
\end{proof}

For constant coefficients the possible limits form the class $\cQ_0^d$
of quadratic irrational bodies. For period two there is an explicit
choice of coefficients for each prescribed limit.

\begin{corollary}
  Every body in $\cK_0^d$ is the limit of a two-periodic
  polar--Minkowski continued fraction with coefficients in $\cK_0^d$.
\end{corollary}
\begin{proof}
  Given $K\in\cK_0^d$, take $L_1=\tfrac12 K^\circ$ and $L_2=K$.  The
  cycle equations hold with $M_1=K$ and $M_2=\tfrac12 K^\circ$, since
  \begin{displaymath}
    (L_1+M_2)^\circ=(K^\circ)^\circ=K,\qquad
    (L_2+M_1)^\circ=(2K)^\circ=\tfrac12 K^\circ.
  \end{displaymath}
  Thus the standard approximants converge to $K$ by
  \Cref{cor:periodic-cycle-convergence}.
\end{proof}

For instance, $\B^d$ occurs as a two-periodic limit. A constant
coefficient generating this ball would have to satisfy
$\B^d+L=(\B^d)^\circ=\B^d$, which forces $L=\{0\}$.

\subsection{Uniform shape constraint and homothetic bounds}
\label{sec:unif-contr-shap}

Assume throughout this subsection that
\begin{equation}
  r_j\B^d\subset L_j\subset\kappa r_j\B^d,
  \qquad j\ge1,
  \label{eq:uniform-shape-bounds}
\end{equation}
for some $r_j>0$ and a fixed $\kappa\in[1,\infty)$. Then
$\sum_jr_j=\infty$ is equivalent both to $\sum_j\|L_j\|=\infty$ and to
exhaustion of $\R^d$ by the Minkowski partial sums. Under these shape
bounds, it is also the exact criterion for convergence.

\begin{theorem}
  \label{thm:uniform-shape-seidel-stern}
  Under \eqref{eq:uniform-shape-bounds}, the standard approximants
  $K_n=P_{1:n}(\{0\})$ converge if and only if
  \begin{equation}
    \sum_{j=1}^{\infty}r_j=\infty.
    \label{eq:unif-shape-condition}
  \end{equation}
  In this case $P_{1:n}(K)$ converges to the same body
  $K_\infty\in\cK_0^d$ in both metrics, uniformly over all compact
  convex terminal sets $K$ containing the origin.
\end{theorem}
\begin{proof}
  If $\sum_jr_j<\infty$, then $\sum_j\|L_j\|\le\kappa\sum_jr_j<\infty$,
  so \Cref{thm:summable-circumradii} gives divergence.

  Conversely, if convergence fails, \Cref{thm:vector-series-criterion}
  gives a sequence satisfying \eqref{eq:vector-series-path} with
  $\sum_j e_j<\infty$, where $e_j=h_{L_j}(x_j)$. Put $a_j=\|x_j\|$.
  For all sufficiently large $j$, we have $a_ja_{j+1}>1$. Since
  $e_{j+1}\ge r_{j+1}a_{j+1}$ and
  $\|x_j-x_{j+2}\|\le\kappa r_{j+1}$, we obtain
  \[
    r_{j+1}\le a_j e_{j+1},\qquad
    a_{j+2}\le a_j+\kappa r_{j+1}\le a_j(1+\kappa e_{j+1}).
  \]
  Since
  \begin{displaymath}
    \prod_j(1+\kappa e_j)\le\exp(\kappa\sum_j e_j)<\infty,
  \end{displaymath}
  the second inequality bounds both parity subsequences of $(a_j)$.
  The first now gives $\sum_jr_j<\infty$. Uniform convergence in both
  metrics follows from \Cref{thm:extremal-criterion}.
\end{proof}

For the numerical continued fractions defined in the introduction, put
\begin{displaymath}
  z_{j:n}:=[\sqrt\kappa\,r_j,\ldots,\sqrt\kappa\,r_n],
  \qquad z_{n+1:n}:=0.
\end{displaymath}
The following scalar comparison holds whether or not the set-valued
continued fraction converges.

\begin{lemma}\label{lem:uniform-shape-sandwich}
  Under \eqref{eq:uniform-shape-bounds}, for $1\le j\le n$,
  \begin{equation}
    \frac{z_{j:n}}{\sqrt\kappa}\B^d
    \subset P_{j:n}(\{0\})
    \subset\sqrt\kappa\,z_{j:n}\B^d.
    \label{eq:uniform-shape-sandwich}
  \end{equation}
\end{lemma}
\begin{proof}
  At level $n+1$, the tail and both bounding balls are $\{0\}$.
  If the inclusions hold at level $j+1$, adding $L_j$ places the
  sum between balls of radii
  $(\sqrt\kappa\,r_j+z_{j+1:n})/\sqrt\kappa$ and
  $\sqrt\kappa(\sqrt\kappa\,r_j+z_{j+1:n})$.
  Taking polars and using
  $z_{j:n}=(\sqrt\kappa\,r_j+z_{j+1:n})^{-1}$ proves the result
  by backward induction.
\end{proof}

\begin{corollary}
  \label{cor:uniform-comparison-family}
  Let $M\in\cK_0^d$ and $0<a\le b<\infty$ be fixed. If
  $a\lambda_j M \subset L_j\subset b\lambda_j M$, $j\ge 1$, where
  $\lambda_j>0$, then the continued fraction converges if and only if
  $\sum_j\lambda_j=\infty$. In that case convergence is uniform over
  compact convex terminal sets containing the origin. In particular,
  this applies to every homothetic sequence $L_j=\lambda_j M$.
\end{corollary}
\begin{proof}
  Choose $r,R>0$ with $r\B^d\subset M\subset R\B^d$ and apply
  \Cref{thm:uniform-shape-seidel-stern} with $r_j=ar\lambda_j$ and
  $\kappa=bR/(ar)$.
\end{proof}

For homothetic coefficients $L_j=\lambda_j L$, the Thompson distance
between any two standard approximants is determined by the centred
inradii. If $r$ is the centred inradius of $L$ and
$u_n=[r\lambda_1,\ldots,r\lambda_n]$, then
\begin{displaymath}
  d_T(K_m,K_n)=|\log(u_m/u_n)|,\qquad m,n\ge1.
\end{displaymath}
In particular, $\Delta_n=|\log(u_n/u_{n-1})|$ for $n\ge2$.
Appendix~\ref{app:homothetic} gives the proof and the corresponding
continuant formula.

The orientations in \eqref{eq:uniform-shape-bounds} are arbitrary.
For example, take $L_j=r_jU_jM_j$ with $U_j\in O(d)$ and
$\B^d\subset M_j\subset\kappa\B^d$.

\begin{remark}
  Under \eqref{eq:uniform-shape-bounds},
  $r_jr_{j+1}\le c_j\le\kappa^2r_jr_{j+1}$ by comparison with the
  inner and outer balls. Even here, \eqref{eq:adjacent-series-condition}
  is only sufficient. For instance, let $L_{2k-1}=\B^d$ and
  $L_{2k}=4^{-k}\B^d$. Then $\sum_j\sqrt{c_j}<\infty$,
  but the standard approximants converge by
  \Cref{thm:uniform-shape-seidel-stern}.
\end{remark}

\subsection{A prescribed terminal body}
\label{sec:prescr-term-body}

When the centred circumradii are summable, convergence depends
on the choice of the terminal set.

\begin{proposition}\label{prop:summable-unit-terminal}
  Suppose that $L_j\in\cK_0^d$ and $\sum_j\|L_j\|<\infty$.
  For a fixed closed convex set $T$ containing the origin,
  $P_{1:n}(T)$ converges if and only if $T=\B^d$.
  In particular, the standard approximants diverge.
  For $T=\B^d$ the approximants converge in both the Thompson
  and Hausdorff metrics to a body $K_*\in\cK_0^d$, and for $n\ge1$,
  \begin{equation}\label{eq:summable-unit-terminal-rate}
    d_T(P_{1:n}(\B^d),K_*)
    \le\sum_{j>n}\log(1+\|L_j\|)
    \le\sum_{j>n}\|L_j\|.
  \end{equation}
\end{proposition}
\begin{proof}
  For fixed $j$ and $n\ge j+1$, order reversal gives
  $P_{j:j+1}(\{0\})\subset P_{j:n}(T)\subset L_j^\circ$.  By
  \Cref{prop:order-interval}, this interval is compact and the two
  metrics induce the same topology on it.
  Since each $P_{L_i}$ is nonexpansive in the Thompson metric
  and $(\B^d)^\circ=\B^d$, for $n\ge2$ we have
  \begin{align*}
    d_T(P_{1:n}(\B^d),P_{1:n-1}(\B^d))
    &\le d_T(P_{L_n}(\B^d),\B^d)\\
    &=d_T(\B^d+L_n,\B^d)=\log(1+\|L_n\|).
  \end{align*}
  Summability gives convergence in both metrics and
  \eqref{eq:summable-unit-terminal-rate}.

  Conversely, suppose that $P_{1:n}(T)$ converges. For each fixed $j$,
  the tail $P_{j:n}(T)$ then converges to some $M_j$. Indeed, the
  prefix $P_{1:j-1}$ is continuous and injective by polarity and
  cancellation, hence a homeomorphism onto its image on the compact
  interval above. Passing to the limit gives $M_j^\circ=L_j+M_{j+1}$.

  Put $\delta_j=\sum_{i\ge j}\|L_i\|$. For every closed convex
  $C$ containing $0$,
  \[
    P_{j:j+1}(C)
    =\bigl(L_j+(L_{j+1}+C)^\circ\bigr)^\circ
    \subset L_{j+1}+C.
  \]
  Iterating this inclusion gives, for $m\ge1$,
  \begin{align*}
    P_{j:j+2m-1}(T)
    &\subset\sum_{k=0}^{m-1}L_{j+2k+1}+T
      \subset T+\delta_j\B^d,\\
    P_{j:j+2m}(T)
    &\subset\sum_{k=0}^{m-1}L_{j+2k+1}
      +P_{L_{j+2m}}(T)
      \subset T^\circ+\delta_j\B^d,
  \end{align*}
  where the last inclusion follows from $P_L(T)\subset T^\circ$.
  Since both subsequences converge to $M_j$, letting $m\to\infty$
  yields $M_j\subset U+\delta_j\B^d$ for both $U=T$ and $U=T^\circ$.
  Consequently,
  \[
    M_j^\circ=L_j+M_{j+1}\subset U+(\|L_j\|+\delta_{j+1})\B^d
    =U+\delta_j\B^d.
  \]
  Put $C=U+\delta_j\B^d$. Since both $M_j$ and $M_j^\circ$ are
  contained in $C$, we have $C^\circ\subset M_j^\circ\subset C$.  Thus
  $\|x\|^2\le1$ for every $x\in C^\circ$, whence $C^\circ\subset\B^d$
  and, by polarity, $\B^d\subset C$.  Letting $j\to\infty$ for both
  choices of $U$ yields $\B^d\subset T\cap T^\circ$, so $T=\B^d$.
\end{proof}

\begin{corollary}
  \label{cor:uniform-shape-unit-terminal}
  Suppose that $r_j>0$ and $1\le\kappa<\infty$ satisfy
  \eqref{eq:uniform-shape-bounds}. Then $P_{1:n}(\B^d)$ converges in
  both metrics, whether or not the standard approximants converge.
\end{corollary}
\begin{proof}
  If $\sum_jr_j=\infty$, apply
  \Cref{thm:uniform-shape-seidel-stern}. Otherwise,
  $\sum_j\|L_j\|\le\kappa\sum_jr_j<\infty$, and
  \Cref{prop:summable-unit-terminal} applies.
\end{proof}

For arbitrary shapes, the unit ball can yield divergent approximants
even when the coefficients are uniformly bounded.

\begin{proposition}\label{prop:unit-terminal-counterexample}
  Let $u_{2k-1}=(1,0)$, $u_{2k}=(1/2,\sqrt3/2)$ and $r_j=2^{-j-4}$.
  For any sequence $(R_j)$ with $R_j\ge10$, put
  \[
    L_j=\{z\in R_j\B^2:|\langle z,u_j\rangle|\le r_j\}.
  \]
  These origin-symmetric bodies belong to $\cK_0^2$, and for $m\ge1$,
  \begin{equation}\label{eq:unit-terminal-counterexample-gap}
    d_H(P_{1:2m}(\B^2),P_{1:2m+1}(\B^2))
    \ge\frac{24}{13}-\frac{25}{24}=\frac{251}{312}.
  \end{equation}
  In particular, $P_{1:n}(\B^2)$ diverges even for $R_j=10$.
\end{proposition}
\begin{proof}
  Fix $n$ and define $x_{n+1}=2$, $x_j=g_j(x_{j+1})$ for $j=n,\ldots,1$,
  where $g_j(t)=(r_j+t/2)^{-1}$. For $t>0$,
  \[
    \frac1{r_j+1/t}\le g_j(g_{j+1}(t))
    =\frac1{r_j+1/(t+2r_{j+1})}\le t+2r_{j+1}.
  \]
  Thus $1/x_j\le r_j+1/x_{j+2}$ and $x_j\le x_{j+2}+2r_{j+1}$
  for $j<n$. Since $x_{n+1}=2$ and $x_n=(1+r_n)^{-1}\le1$, we have
  $x_j\le2+2\sum_i r_i<3$ for every $j$. Iterating the first
  inequality for even $n$ and the second for odd $n$ gives
  \[
    \frac1{x_1}\le\frac12+\sum_{k\ge1}r_{2k-1}=\frac{13}{24}
      \quad(n\text{ even}),\qquad
    x_1\le1+2\sum_{k\ge1}r_{2k}=\frac{25}{24}
      \quad(n\text{ odd}).
  \]

  For $C_j:=P_{j:n}(\B^2)$ we claim that
  \[
    \|C_j\|=h_{C_j}(u_j)=x_j\quad(1\le j\le n),\qquad
    h_{C_j}(u_{j-1})=x_j/2\quad(2\le j\le n).
  \]
  We proceed by backward induction. At step $j$, the input
  $M=C_{j+1}$ is origin-symmetric, $\|M\|\le3$ and
  $h_M(u_j)=x_{j+1}/2$. These properties hold initially since
  $C_{n+1}=\B^2$ and $x_{n+1}=2$. Put
  $q:=r_j+x_{j+1}/2=1/x_j<2$ and choose a unit vector $w\perp u_j$.
  Since $R_j\ge10$, the set $L_j$ contains $r_ju_j+[-9,9]w$.
  Translating this segment by a point of $M$ attaining $h_M(u_j)$
  moves it to the line $\langle z,u_j\rangle=q$ and shifts it by
  at most $3$ in the $w$-direction. Thus
  $qu_j+[-6,6]w\subset L_j+M$.
  By symmetry and convexity,
  \[
    [-q,q]u_j+[-6,6]w\subset L_j+M
    \subset\{z:|\langle z,u_j\rangle|\le q\}.
  \]
  The rectangle contains $q\B^2$ and, for $j>1$, the point
  $2qu_{j-1}$, since its coordinates are $q$ and $\pm\sqrt3q$
  with $\sqrt3q<6$.
  Taking polars gives $x_ju_j\in C_j\subset x_j\B^2$ and, for $j>1$,
  $h_{C_j}(u_{j-1})\le x_j/2$. Since
  $\langle u_j,u_{j-1}\rangle=1/2$ for $j>1$, the point $x_ju_j$
  attains the last bound. This completes the induction. Comparing
  support functions in direction $u_1$ at depths $2m$ and $2m+1$ proves
  \eqref{eq:unit-terminal-counterexample-gap}.
\end{proof}

\section{Examples}
\label{sec:examples}

\subsection{Examples of non-constant sequences}
\label{sec:exampl-non-const}

\begin{example}[Convergence with summable inradii and unbounded axis ratios]
  For $a,b>0$, let
  \begin{displaymath}
    E(a,b):=\left\{(x,y)\in\R^2: x^2/a^2+y^2/b^2\le1\right\}.
  \end{displaymath}
  Put $L_j=E(2^j,2^{-j})$ for odd $j$ and $L_j=E(2^{-j},2^j)$ for
  even $j$. The centred inradii $2^{-j}$ are summable.
  The ratio of the longer to the shorter semiaxis tends to infinity, so
  \eqref{eq:uniform-shape-bounds} fails. Since
  $E(a,b)^\circ=E(a^{-1},b^{-1})$, comparison of the corresponding
  semiaxes gives $c_j=1/2$ for every $j$. Thus $\beta(c_j)=1/2$, and
  \eqref{eq:beta-product-gap} gives $\e^{\Delta_n}-1\le4(1/2)^{n-2}$.
  The standard approximants therefore converge with
  $\Delta_n=O(2^{-n})$ despite the summability of the inradii.
\end{example}

\begin{example}[Alternating polar shapes]
  Let $Q\in\cK_0^d$, and put $Q_j:=Q$ for odd $j$ and $Q_j:=Q^\circ$
  for even $j$. For positive numbers $\ell_j$, set $L_j:=\ell_jQ_j$.
  Then the standard approximants are exactly $K_n=a_n Q^\circ$,
  $n\ge1$, where $a_n:=[\ell_1,\dots,\ell_n]$.  Indeed, descending
  induction shows that the truncated tail beginning at $j$ is
  $a_{j,n}Q_j^\circ$, where $a_{n+1,n}:=0$ and
  $a_{j,n}:=1/(\ell_j+a_{j+1,n})$.  The induction works because
  $\ell_jQ_j+a_{j+1,n}Q_{j+1}^\circ =(\ell_j+a_{j+1,n})Q_j$.  By the
  Seidel--Stern and Stern--Stolz theorems, $K_n$ converges if and only if
  $\sum_j\ell_j=\infty$. This scalar reduction applies even when
  $Q$ and $Q^\circ$ are not homothetic.

  Since $Q_{j+1}^\circ=Q_j$, we have $c_j=\ell_j\ell_{j+1}$.  For
  example, take $d=2$, $Q=[-1,1]^2$ and $\ell_j=1$ for every $j$.
  Here $c_j=1$ and $\beta(1)=\tau^{-2}$, where
  $\tau=(1+\sqrt5)/2$. Hence \eqref{eq:beta-product-gap} gives
  $\Delta_n=O(\tau^{-2n})$. The scalar reduction gives the leading
  constant. Writing $F_0=0$, $F_1=1$ for the initial Fibonacci
  numbers, we have $a_n=F_n/F_{n+1}$, so
  $K_n\to\tau^{-1}Q^\circ$. Cassini's identity
  $F_{n-1}F_{n+1}-F_n^2=(-1)^n$ and $F_n\sim\tau^n/\sqrt5$ give
  \begin{displaymath}
    \Delta_n=\left|\log\frac{F_n^2}{F_{n-1}F_{n+1}}\right|
    \sim 5\tau^{-2n}.
  \end{displaymath}\ignorespaces
  For $\ell_j=2^{-j}$, the sum $\sum_j\ell_j$ is finite. The
  even and odd scalar approximants have distinct limits, and so do
  the corresponding set-valued approximants.
\end{example}

\begin{example}[Rotating ellipses and the power-law threshold]
  \label{ex:rotating-ellipses}
  Fix $p>0$, $\kappa>1$, and $\theta\in\R$ with $\theta/\pi$
  irrational.  Let $R_{\alpha}$ denote rotation through angle $\alpha$
  and set $L_j:=j^{-p}R_{j\theta}E(\kappa,1)$, $j\ge1$, where
  $E(\kappa,1)$ is the centred ellipse with semiaxes $\kappa,1$. Note
  that $L_j\to\{0\}$ in the Hausdorff metric. The coefficients $L_j$
  are non-homothetic and change orientation at each step, yet
  $j^{-p}\B^2\subset L_j\subset\kappa j^{-p}\B^2$.
  For $p>1$ the even and odd limits of $K_n$ are distinct by
  \Cref{thm:uniform-shape-seidel-stern}, while $P_{1:n}(\B^2)$
  converges by \Cref{prop:summable-unit-terminal}. For $p\le1$ the
  approximants converge to a common limit uniformly over all compact
  convex terminal sets containing the origin.

  To estimate the rate, write $E:=E(\kappa,1)$ and put
  \begin{displaymath}
    \gamma:=\max\{c>0:cR_\theta E^\circ\subset E\}.
  \end{displaymath}
  We have $R_\theta E^\circ\subset\B^2\subset E$. Let $e_2=(0,1)$ be
  the minor-axis direction of $E$. Then
  $\partial(R_\theta E^\circ)\cap\Sph^1=\{\pm R_\theta e_2\}$ and
  $\partial E\cap\Sph^1=\{\pm e_2\}$.  These pairs are disjoint
  because $\theta\notin\pi\mathbb Z$.  Thus
  $R_\theta E^\circ\subset\inte E$. By compactness,
  $(1+\eps)R_\theta E^\circ\subset E$ for some $\eps>0$, so
  $\gamma\ge 1+\eps>1$. Applying $R_{-j\theta}$ shows that
  $cL_{j+1}^\circ\subset L_j$ is equivalent to
  $c[j(j+1)]^p R_\theta E^\circ\subset E$. Hence
  $c_j=\gamma/[j(j+1)]^p$. Put
  \begin{displaymath}
    b_j:=-\log\beta(c_j)=2\operatorname{arsinh}\!\left(
      \frac{\sqrt\gamma}{2[j(j+1)]^{p/2}}\right).
  \end{displaymath}
  The first bound in \eqref{eq:beta-product-gap} and
  $c_1=\gamma/2^p$ give
  \begin{displaymath}
    \Delta_n\le \e^{\Delta_n}-1
    \le \frac{2}{c_1}\prod_{j=2}^{n-1}\beta(c_j)
    =\frac{2^{p+1}}{\gamma}\exp\!\left(-\sum_{j=2}^{n-1} b_j\right).
  \end{displaymath}
  For $0<p<1$, $b_j\sim\sqrt\gamma\,j^{-p}$, so
  $\sum_{j=2}^{n-1}b_j\sim\sqrt\gamma\,n^{1-p}/(1-p)$.
  Each $P_{L_j}$ is injective by polarity and cancellation of $h_{L_j}$.
  Since $L_n^\circ\ne\{0\}$, we have $K_n\ne K_{n-1}$, so
  $\Delta_n>0$. Taking logarithms yields
  \begin{displaymath}
    \limsup_{n\to\infty}\frac{\log\Delta_n}{n^{1-p}}
    \le-\frac{\sqrt\gamma}{1-p}.
  \end{displaymath}
  For $p=1$, the expansion $\operatorname{arsinh} x=x+O(x^3)$ at
  zero gives $b_j=\sqrt\gamma/j+O(j^{-2})$. Hence
  $\sum_{j=2}^{n-1}b_j=\sqrt\gamma\log n+O(1)$ and
  $\Delta_n=O(n^{-\sqrt\gamma})$.
\end{example}

\begin{example}[Effect of a nonconformal linear map]
  \label{ex:nonconformal-change}
  Let $d\ge2$ and let $G\in\GL(d)$ be such that $G^\top G$ is not
  a scalar multiple of the identity. There exists a sequence of
  centred ellipsoids $L_j\in\cK_0^d$ such that, for every $t>0$,
  the standard approximants with coefficients $tL_j$ converge,
  whereas those with coefficients $tGL_j$ diverge.
  To construct the ellipsoids, put $H=(G^\top G)^{-1}$. Choose
  orthonormal eigenvectors $e_1,e_2$ of $H$ with eigenvalues
  $\lambda_1>\lambda_2$, and set
  \[
    u:=\tfrac{1}{\sqrt{2}}(e_1+e_2),\qquad
    v:=\tfrac{1}{\sqrt{2}}(e_1-e_2).
  \]
  Then $u\perp v$, while
  \[
    \langle (G^\top)^{-1}u,(G^\top)^{-1}v\rangle
    =\langle u,Hv\rangle
    =\tfrac 12 (\lambda_1-\lambda_2)>0.
  \]
  Put $\eps_j=j^{-2}$, and take $w_j=u$ for odd $j$ and $w_j=v$ for
  even $j$. Let $L_j$ be the centred ellipsoid with semiaxis $\eps_j$
  in direction $w_j$ and all semiaxes in $w_j^\perp$ equal to~$1$.  We
  first verify convergence for the coefficients $tL_j$.  The ellipsoid
  $L_{j+1}^\circ$ has semiaxis $\eps_{j+1}^{-1}$ in direction
  $w_{j+1}$ and unit semiaxes in its orthogonal complement. Since
  $w_j\perp w_{j+1}$, comparison along the common principal axes gives
  \[
    c_j=\max\{c>0:cL_{j+1}^\circ\subset L_j\}
    =\min\{\eps_j,\eps_{j+1}\}=(j+1)^{-2}.
  \]
  Replacing $L_j$ by $tL_j$ multiplies $c_j$ by $t^2$. Thus
  $\sum_{j\ge1}\sqrt{t^2c_j}=t\sum_{j\ge1}(j+1)^{-1}=\infty$,
  and convergence follows from \Cref{cor:variable-bound}.

  For the transformed coefficients, put $u':=(G^\top)^{-1}u$ and
  $v':=(G^\top)^{-1}v$. We have $\langle u',v'\rangle>0$, and
  $h_{tGL_{2k-1}}(u')=t\eps_{2k-1}$, $h_{tGL_{2k}}(v')=t\eps_{2k}$.
  Both sequences are summable over $k$ for every $t>0$, so
  \Cref{cor:vector-series-two-directions} gives divergence.
\end{example}

\subsection{Examples of divergent continued fractions}
\label{sec:exampl-divergent}

The next examples show that neither the centred inradii nor the
sums of adjacent pairs determine convergence. All coefficients in
this subsection are origin-symmetric planar bodies.

\subsubsection{Exhaustion and centred inradii}
\label{sec:exaust-sequ-with}

We say that the Minkowski partial sums $\Sigma_n:=L_1+\cdots+L_n$
exhaust $\R^d$ if every compact set is contained in some $\Sigma_n$.
Write $r_0(K):=\max\{r\ge0:r\B^d\subset K\}$ for the centred inradius of
$K\in\cK_0^d$.

\begin{theorem}
  \label{thm:inradius-counterexample}
  In each of the following cases there is a sequence of
  origin-symmetric ellipses $L_j\subset\B^2$ whose partial sums $\Sigma_n$
  exhaust $\R^2$ and whose standard approximants diverge.
  \begin{enumerate}[label=\textup{(\roman*)},leftmargin=2.4em]
  \item $\sum_jr_0(L_j)<\infty$,
  \item $\sum_jr_0(L_j)=\infty$.
  \end{enumerate}
  In both cases there is a $\gamma>0$ such that
  \begin{equation}
    \liminf_{m\to\infty}d_H(K_{2m},K_{2m+1})\ge\gamma.
    \label{eq:counter-gap}
  \end{equation}
\end{theorem}
\begin{proof}
  (i) We adapt the segment example of \cite[Example~4.6]{Molchanov2015}.
  Take the unit vectors $u=(1,0)$ and $v=(1/2,\sqrt3/2)$ as in
  \Cref{prop:unit-terminal-counterexample}. For $w=u,v$, let $w^\perp$
  be the rotation of $w$ through $\pi/2$. Let $E_w(\eps)$ be the centred
  ellipse with semiaxes of lengths $1$ in direction $w$ and $\eps$ in
  direction $w^\perp$. Set
  $L_{2k-1}=E_u(2^{-k})$ and $L_{2k}=E_v(2^{-k})$.  Since
  $\langle u^\perp,v^\perp\rangle=1/2$ and
  $h_{L_{2k-1}}(u^\perp)=h_{L_{2k}}(v^\perp)=2^{-k}$,
  \Cref{cor:vector-series-two-directions} gives divergence.  Each sum
  $L_{2k-1}+L_{2k}$ contains the parallelogram $[-u,u]+[-v,v]$, so the
  partial sums exhaust the plane. All ellipses lie in $\B^2$ and their
  inradii sum to $2\sum_{k\ge1}2^{-k}$. Since the parity limits are
  distinct, $d_H(K_{2m},K_{2m+1})\to d_H(K^-,K^+)>0$, proving
  \eqref{eq:counter-gap}.

  \smallskip
  \noindent (ii) Put $r_{2k-1}=k^{-3}$, $r_{2k}=k^{-1}$ and
  $\sigma_k=(-1)^k$. Define
  \[
    x_{2k-1}=\frac{(k+10,\sigma_k)}{\sqrt5},\qquad
    x_{2k}=\frac{2\sqrt5}{2k+21}(2,\sigma_k).
  \]
  Then $\langle x_{2k-1},x_{2k}\rangle
  =\langle x_{2k},x_{2k+1}\rangle=2$, so $x_j-x_{j+2}$ is
  perpendicular to $x_{j+1}$. Each odd increment has norm $1$,
  and each even increment has norm less than $1$ because
  $\|x_{2k}\|=10/(2k+21)<1/2$.

  Take $L_j$ to be the centred ellipse whose semiaxis in direction
  $x_j$ has length $r_j$ and whose perpendicular semiaxis has length
  $1$. Thus
  $L_j\subset\B^2$, $r_0(L_j)=r_j$ and $x_j-x_{j+2}\in L_{j+1}$.
  Moreover,
  \[
    \sum_j h_{L_j}(x_j)=\sum_j r_j\|x_j\|<\infty,
  \]
  since the terms with indices $2k-1$ and $2k$ are both $O(k^{-2})$.
  Thus \Cref{thm:vector-series-criterion} gives divergence and
  \eqref{eq:counter-gap} follows as in~(i). Since $\sum_jr_j=\infty$,
  the partial sums of the inscribed balls $r_j\B^2\subset L_j$
  exhaust the plane. The continued fraction for these balls converges
  by \Cref{thm:uniform-shape-seidel-stern}.
\end{proof}

\subsubsection{Identical consecutive sums}

Even complete knowledge of every sum of two adjacent coefficients
does not determine convergence.

\begin{proposition}
  \label{prop:identical-adjacent-sums}
  \label{cor:identical-even-block-sums}
  There are two sequences $(L_j)$ and $(\widetilde L_j)$ of origin-symmetric bodies
  in $\cK_0^2$ with $L_j+L_{j+1}=\widetilde L_j+\widetilde L_{j+1}$,
  $j\ge1$, such that the standard approximants diverge for $(L_j)$
  and converge for $(\widetilde L_j)$. They satisfy
  \begin{displaymath}
    L_j,\widetilde L_j\subset\frac98\B^2,\qquad
    \frac{\sqrt3}{2}\B^2\subset L_j+L_{j+1}\subset\frac94\B^2.
  \end{displaymath}
  The centred inradii of the $L_j$ are summable, while every
  $\widetilde L_j$ contains $(\sqrt3/4)\B^2$.
  For either choice $A_i=L_i$ or $A_i=\widetilde L_i$ we have
  \begin{displaymath}
    \frac{\sqrt3}{6}\B^2
    \subset\frac1m\sum_{i=j}^{j+m-1}A_i
    \subset\frac98\B^2,\qquad j\ge1,\quad m\ge2.
  \end{displaymath}
\end{proposition}
\begin{proof}
  Put
  \begin{displaymath}
    u:=(1,0),\quad v:=(1/2,\sqrt3/2),\quad
    K:=[-u,u],\quad M:=[-v,v],\quad H:=\tfrac12(K+M).
  \end{displaymath}
  With $\eps_k=2^{-k-3}$, take
  \begin{align*}
    L_{2k-1}
    &=K+\eps_k\B^2, \qquad L_{2k}=M+\eps_k\B^2,\\
    \widetilde L_{2k-1}
    &=H+\eps_k\B^2,\qquad
      \widetilde L_{2k}=H+\eps_k\B^2.
  \end{align*}
  With $u^\perp,v^\perp$ obtained by rotating $u,v$ through $\pi/2$,
  we have $h_{L_{2k-1}}(u^\perp)=h_{L_{2k}}(v^\perp)=\eps_k$.
  Since $\langle u^\perp,v^\perp\rangle=1/2$,
  \Cref{cor:vector-series-two-directions} gives divergence.
  The sides of the parallelogram $K+M$ are at distance
  $\sqrt3/2$ from the origin, so $(\sqrt3/4)\B^2\subset H\subset\B^2$.
  Thus every $\widetilde L_j$ contains the same ball, and the
  approximants converge by \Cref{cor:uniform-c-inradius}. Since
  $2H=K+M$, the adjacent sums agree both within and across the pairs,
  and each contains $(\sqrt3/2)\B^2$. The upper bounds follow from
  $K,M,H\subset\B^2$ and $\eps_k<1/8$.
  Each thickened segment has inradius $\eps_k$, attained in the
  perpendicular direction, and $\sum_k\eps_k<\infty$.

  Pairing proves equality of the sums over all blocks of even length.
  A block of length $m\ge2$ contains $\lfloor m/2\rfloor$ disjoint
  adjacent pairs.
  Hence, for either sequence,
  \begin{displaymath}
    \left\lfloor\frac m2\right\rfloor\frac{\sqrt3}{2}\B^2
    \subset\sum_{i=j}^{j+m-1}A_i\subset\frac{9m}{8}\B^2.
  \end{displaymath}
  Divide by $m$ and use $\lfloor m/2\rfloor\ge m/3$.
\end{proof}

Thus no necessary and sufficient criterion can depend only on the
adjacent sums, or even on all consecutive sums of even length.
Uniform eccentricity bounds on all blocks of length at least two,
with inradii growing linearly in the length, are also insufficient.

\subsection{Coefficients with the origin on the boundary}
\label{sec:coeff-outs-ck_0d}

\begin{example}[Three disks with the origin on their boundaries]
  Let $u_1,u_2,u_3$ be the vertices of an equilateral triangle
  inscribed in the unit circle and centred at the origin. Extend them
  periodically by $u_{j+3}=u_j$, and put $L_j=u_j+\B^2$, $j\ge1$.
  Each $L_j$ is a unit disk with $0\in\partial L_j$, so
  $K_1=L_1^\circ$ is unbounded. We show that $K_n\in\cK_0^2$ for
  $n\ge4$ and that this tail converges in the Thompson metric.

  Write $h_j=h_{L_j}$. Since $h_j(x)=\|x\|+\langle u_j,x\rangle$, its
  zero set is the ray $\{-t u_j:t\ge0\}$. Suppose that
  $x_j-x_{j+2}\in L_{j+1}$ for all $j$ and that
  $\sum_j h_j(x_j)<\infty$. We first show that $(x_j)$ is bounded.
  The equilateral geometry gives $\|u_j+u_{j+2}\|=1$, so
  \begin{displaymath}
    h_j(x)+h_{j+2}(x)
    =2\|x\|+\langle u_j+u_{j+2},x\rangle
    \ge\|x\|.
  \end{displaymath}
  Also, $L_{j+1}\subset 2\B^2$, so $\|x_j-x_{j+2}\|\le2$.
  Since $h_{j+2}$ is $2$-Lipschitz, we obtain
  \begin{displaymath}
    \|x_j\|
    \le h_j(x_j)+h_{j+2}(x_j)
    \le h_j(x_j)+h_{j+2}(x_{j+2})+4.
  \end{displaymath}
  The right-hand side is bounded.  We may therefore choose a
  subsequence along which $(x_{3k+1},x_{3k+2})\to(x,y)$. Since
  $h_j(x_j)\to0$, periodicity and continuity give $h_1(x)=h_2(y)=0$.
  Thus $x=-a u_1$ and $y=-b u_2$ for some $a,b\ge0$, whence
  $\langle x,y\rangle =ab\langle u_1,u_2\rangle=-\tfrac12 ab\le0$.
  This rules out $\liminf_{j\to\infty}\langle x_j,x_{j+1}\rangle>1$.
  By \Cref{thm:vector-series-criterion}, the standard approximants
  converge locally.

  Finally, both $L_1+L_3$ and $L_2+L_4$ are disks of radius $2$
  whose centres have norm $1$. Each therefore contains $\B^2$.
    By the proof of \Cref{thm:vector-series-criterion}, the inclusion
  $\B^2\subset L_1+L_3$ makes $K_3$ bounded, while
  $\B^2\subset L_2+L_4$ makes $P_{2:4}(\{0\})$ bounded.
  Hence $K_4=(L_1+P_{2:4}(\{0\}))^\circ$ contains a ball about the
  origin. Since $K_4\subset K_n\subset K_3$ for $n\ge4$, the local
  limit belongs to $\cK_0^2$ and this tail converges to it in the
  Thompson metric.
\end{example}

\begin{example}[Divergence for rotating half-disks]
  Let $u_j=(\cos(j\pi/3),\sin(j\pi/3))$ and put
  \begin{displaymath}
    L_j=\{y\in4\B^2:\langle y,u_j\rangle\le0\},
    \qquad j\ge1.
  \end{displaymath}
  These coefficients are congruent half-disks, periodic with period
  six, and $0\in\partial L_j$ for every $j$. The standard approximants
  diverge.  Indeed, take $x_j=2u_j$. Since $u_j$ is the outer normal
  to the flat edge of $L_j$, we have $h_{L_j}(x_j)=0$. Moreover,
  consecutive normals make an angle of $\pi/3$, so
  $\langle x_j,x_{j+1}\rangle=4\cos(\pi/3)=2$.  It remains to check
  that $x_j-x_{j+2}\in L_{j+1}$.  The vectors $u_j$ and $u_{j+2}$ have
  the same projection onto $u_{j+1}$, since they make angles $-\pi/3$
  and $\pi/3$ with it.  Hence
  \begin{displaymath}
    \langle x_j-x_{j+2},u_{j+1}\rangle=0,
    \qquad
    \|x_j-x_{j+2}\|=4\sin(\pi/3)=2\sqrt3<4.
  \end{displaymath}
  Thus the increment lies on the flat edge of $L_{j+1}$.  The sequence
  $(x_j)$ satisfies \eqref{eq:vector-series-path}, while its support
  sum is zero. By \Cref{thm:vector-series-criterion}, the even and odd
  limits are distinct.  In fact, both limits belong to $\cK_0^2$. To
  see this, note that $h_{L_j}$ vanishes on the unit circle only at
  $u_j$.  Since $u_1\ne u_3$, the support function of $L_1+L_3$ is
  strictly positive in every unit direction. The same holds for
  $L_2+L_4$. Thus both sums contain the origin in their interiors.
  By \Cref{thm:vector-series-criterion},
  all sufficiently late approximants, and hence both parity limits,
  lie between two fixed balls of positive radii.
\end{example}

\appendix

\section{Exact Thompson gaps for homothetic coefficients}
\label{app:homothetic}

\begin{proposition}
  \label{prop:homothetic-gap-comparison}
  Let $L_j=\lambda_j L$, where $L\in\cK_0^d$ has centred inradius $r$
  and $\lambda_j>0$. Put $p_j=r\lambda_j$ and
  $u_n=[p_1,\ldots,p_n]$. Then
  \begin{equation}
    d_T(K_m,K_n)=|\log(u_m/u_n)|,\qquad m,n\ge1.
    \label{eq:homothetic-gap-comparison}
  \end{equation}
  If $\sum_j\lambda_j=\infty$, then $K_n\to K_\infty$,
  $u_n\to u_\infty>0$ and
  $d_T(K_n,K_\infty)=|\log(u_n/u_\infty)|$.
\end{proposition}
\begin{proof}
  Set $Q=r^{-1}L$, so $L_j=p_jQ$ and $Q^\circ\subset\B^d\subset Q$.
  Since the centred inradius of $Q$ is $1$, there is a unit vector
  $v$ with $h_Q(v)=1$. Thus $v\in Q^\circ\subset\B^d$, whence
  $h_{Q^\circ}(v)=1$. Write $C_{j:k}=P_{j:k}(\{0\})$ and
  $s_{j:k}=[p_j,\ldots,p_k]$, with $C_{k+1:k}=\{0\}$ and
  $s_{k+1:k}=0$. We first show that
  \begin{equation}\label{eq:alpha-tail-sandwich}
    s_{j:k}Q^\circ\subset C_{j:k}\subset s_{j:k}Q,
    \qquad h_{C_{j:k}}(v)=s_{j:k}.
  \end{equation}\ignorespaces
  The inclusions hold for the empty tail. If they hold at $j+1$, put
  $s=s_{j+1:k}$. Then
  $(p_j+s)Q^\circ\subset p_jQ+C_{j+1:k}\subset(p_j+s)Q$.  Polarity
  gives the inclusions at $j$, since $s_{j:k}=(p_j+s)^{-1}$.  Both
  bounding bodies have support value $s_{j:k}$ at $v$.

  Fix $m<n$. At level $m+1$ the two tails are $A=\{0\}$ and
  $B=C_{m+1:n}$ with scalar values $a=0$ and $b=s_{m+1:n}>0$.
  Thus $(a/b)B\subset A\subset B$. Suppose these inclusions hold
  at level $j+1$, with the two tails ordered by inclusion and
  corresponding scalar values $0\le a\le b$, $b>0$. Put $p=p_j$. Since
  $B\subset bQ$ by \eqref{eq:alpha-tail-sandwich}, pointwise on the sphere
  \[
    1\le\frac{p h_Q+h_B}{p h_Q+h_A}
    \le\frac{p h_Q+h_B}{p h_Q+(a/b)h_B}
    \le\frac{p+b}{p+a}.
  \]
  Taking polars gives
  \[
    \frac{p+a}{p+b}P_{pQ}(A)\subset P_{pQ}(B)\subset P_{pQ}(A).
  \]
  These are the required inclusions at level $j$, since the new
  scalar values are $(p+b)^{-1}\le(p+a)^{-1}$. At level $1$ we
  obtain $d_T(K_m,K_n)\le|\log(u_m/u_n)|$. The reverse inequality
  follows by evaluating the support functions at $v$ in
  \eqref{eq:alpha-tail-sandwich}.

  If $\sum_j\lambda_j=\infty$, \Cref{cor:uniform-comparison-family}
  gives $K_n\to K_\infty$ in $d_T$. Thus
  $u_n=h_{K_n}(v)\to h_{K_\infty}(v)=:u_\infty>0$.  Passing to the
  limit in the finite identity gives the asserted distance to
  $K_\infty$.
\end{proof}

For an explicit expression, write the $n$-th scalar approximant
$u_n=a_n/b_n$ as the ratio of the continuants given by $a_0=0$,
$a_1=b_0=1$, $b_1=p_1$, and
\begin{displaymath}
  a_n=p_na_{n-1}+a_{n-2},\qquad b_n=p_nb_{n-1}+b_{n-2},
  \qquad n\ge2.
\end{displaymath}
The recurrence gives $a_nb_{n-1}-a_{n-1}b_n=(-1)^{n-1}$, so
\eqref{eq:homothetic-gap-comparison} yields
\begin{displaymath}
  \e^{\Delta_n}-1
  =1/\min\{a_nb_{n-1},a_{n-1}b_n\},\qquad n\ge2.
\end{displaymath}
In particular, $\e^{\Delta_{2m+1}}-1=1/(a_{2m}b_{2m+1})$ for $m\ge1$. In the
convergent case, substitution in \eqref{eq:terminal-error-Delta} and
\eqref{eq:terminal-error-Hausdorff} gives the uniform error bounds for
arbitrary terminal bodies.

\section*{Acknowledgements}

The authors are grateful to Gilles Bonnet for discussions at earlier
stages of this work.

The authors used ChatGPT (OpenAI) to relate hyperbolic functions to
the Thompson metric for the polar--Minkowski maps, to derive candidate
bounds on the rate of convergence, and to work out examples and
counterexamples. The authors take full responsibility for the
mathematical arguments and results.


\begin{thebibliography}{10}

\bibitem{BeardonShort2010}
A.~F. Beardon and I.~Short.
\newblock The {Seidel}, {Stern}, {Stolz} and {Van Vleck} theorems on continued
  fractions.
\newblock {\em Bulletin of the London Mathematical Society}, 42(3):457--466,
  2010.

\bibitem{Chen2026}
S.~Chen, Y.~Li, D.~Xi, and Z.-F. Xu.
\newblock The {Mahler} conjecture in three dimensions, 2026.
\newblock arXiv:2605.09334, version 3, June 2026.

\bibitem{IriyehShibata2020}
H.~Iriyeh and M.~Shibata.
\newblock Symmetric {Mahler}'s conjecture for the volume product in the
  3-dimensional case.
\newblock {\em Duke Mathematical Journal}, 169(6):1077--1134, 2020.

\bibitem{LawsonLim2012}
J.~Lawson and Y.~Lim.
\newblock A {Lipschitz} constant formula for vector addition in cones with
  applications to {Stein}-like equations.
\newblock {\em Positivity}, 16(1):81--95, 2012.

\bibitem{LemmensNussbaum2012}
B.~Lemmens and R.~D. Nussbaum.
\newblock {\em Nonlinear Perron--Frobenius Theory}, volume 189 of {\em
  Cambridge Tracts in Mathematics}.
\newblock Cambridge University Press, Cambridge, 2012.

\bibitem{Mahler1938}
K.~Mahler.
\newblock Ein {Minimalproblem} f{\"u}r konvexe {Polygone}.
\newblock {\em Mathematica (Zutphen)}, B7:118--127, 1938.

\bibitem{MR3837277}
V.~Milman and L.~Rotem.
\newblock Non-standard constructions in convex geometry: geometric means of
  convex bodies.
\newblock In {\em Convexity and concentration}, volume 161 of {\em IMA Vol.
  Math. Appl.}, pages 361--390. Springer, New York, 2017.

\bibitem{MR3660690}
V.~Milman and L.~Rotem.
\newblock ``{I}rrational'' constructions in convex geometry.
\newblock {\em St. Petersburg Mathematical Journal}, 29(1):165--175, 2018.

\bibitem{Molchanov2015}
I.~Molchanov.
\newblock Continued fractions built from convex sets and convex functions.
\newblock {\em Communications in Contemporary Mathematics}, 17(5):1550003,
  2015.

\bibitem{ReemReich2018}
D.~Reem and S.~Reich.
\newblock Fixed points of polarity type operators.
\newblock {\em Journal of Mathematical Analysis and Applications},
  467(2):1208--1232, 2018.

\bibitem{Reisner}
S.~Reisner.
\newblock Zonoids with minimal volume-product.
\newblock {\em Mathematische Zeitschrift}, 192(3):339--346, 1986.

\bibitem{Rockafellar1970}
R.~T. Rockafellar.
\newblock {\em Convex Analysis}.
\newblock Princeton University Press, 1970.

\bibitem{SaintRaymond1981}
J.~Saint~Raymond.
\newblock Sur le volume des corps convexes sym{\'e}triques.
\newblock In {\em S{\'e}minaire d'Initiation {\`a} l'Analyse, 20e ann{\'e}e:
  1980/1981}, volume~46 of {\em Publications Math{\'e}\-matiques de
  l'Universit{\'e} Pierre et Marie Curie}. Universit{\'e} Paris VI, Paris,
  1981.
\newblock Exp.~11, 25~pp.

\bibitem{Santalo1949}
L.~A. Santal{\'o}.
\newblock Un invariante af{\'i}n para los cuerpos convexos del espacio de {$n$}
  dimensiones.
\newblock {\em Portugaliae Mathematica}, 8:155--161, 1949.

\bibitem{Schneider2014}
R.~Schneider.
\newblock {\em Convex Bodies: The {Brunn--Minkowski} Theory}, volume 151 of
  {\em Encyclopedia of Mathematics and its Applications}.
\newblock Cambridge University Press, Cambridge, 2nd edition, 2014.

\bibitem{Thompson1963}
A.~C. Thompson.
\newblock On certain contraction mappings in a partially ordered vector space.
\newblock {\em Proceedings of the American Mathematical Society}, 14:438--443,
  1963.

\end{thebibliography}

\end{document}